\documentclass[a4paper]{amsart}
\usepackage{hyperref}

\usepackage[skip=5pt plus1pt, indent=15pt]{parskip}

\theoremstyle{plain}
\newtheorem{theo}{Theorem}[section]
\newtheorem{theoA}{Theorem}

\newtheorem{prop}[theo]{Proposition}
\newtheorem{propA}[theoA]{Proposition}
\newtheorem{lemma}[theo]{Lemma}
\newtheorem{coro}[theo]{Corollary}
\theoremstyle{definition}
\newtheorem{rem}[theo]{Remark}

\newcommand{\C}{\mathbb{C}}
\newcommand{\R}{\mathbb{R}}
\newcommand{\Z}{\mathbb{Z}}
\newcommand{\D}{\mathbb{D}}
\newcommand{\T}{\mathbb{T}}

\renewcommand{\Re}{\operatorname{Re}}
\renewcommand{\Im}{\operatorname{Im}}
\newcommand{\Log}{\operatorname{Log}}
\newcommand{\Arg}{\operatorname{Arg}}
\newcommand{\supp}{\operatorname{supp}}
\newcommand{\sgn}{\operatorname{sgn}}

\title[Extremal properties of $\mathcal{B}$ on Hardy spaces]{Extremal properties of the backward shift operator on Hardy spaces}

\author[V. Andersson]{Viktor Andersson}
\address{Department of Mathematical Sciences, Norwegian University of Science and Technology (NTNU), 7491 Trondheim, Norway}
\email{viktor.andersson@ntnu.no}

\author[K. Bampouras]{Konstantinos Bampouras}
\address{Department of Mathematics and Systems Analysis, School of Science, Aalto University, Espoo, Finland}
\email{konstantinos.bampouras@aalto.fi}

\author[A. Llinares]{Adri\'an Llinares}
\address{Departamento de Matem\'aticas, Facultad de Ciencias, Universidad Aut\'onoma de Madrid. C/ Francisco Tom\'as y Valiente 7, 28049 Madrid, Spain}
\email{adrian.llinares@uam.es}

\date{\today}



\begin{document}
	
	\begin{abstract}
        We prove that the backward shift operator is a norm-attaining operator from $H^p$ to $H^q$ for every $p \geq q$ and every finite $q$ when $p = \infty$. Moreover, we characterize all their extremal functions, showing in particular that all of them are bounded when $(p,q) \neq (2,2)$.

        Regarding the actual values of the norms, we show that the backward shift (and its iterates) are contractive operators from $H^p$ to $H^q$ when $q \leq 4 \left(1 - \frac{1}{p} \right)$. If $C_{p,q}$ denotes the norm of $\mathcal{B} : H^p \to H^q$, we express $C_{\infty, q}$ as a Poisson integral uniquely determined by $q$. From this expression we compute $C_{\infty,6}$ and $C_{\infty, 8}$; and show that
            \[
                C_{\infty,q} \approx 2 \left(1 - \dfrac{1}{q} \right) \left( \dfrac{\Gamma \left(\frac{q-1}{2} \right)}{\sqrt{\pi} (q - 1) \Gamma \left( \frac{q}{2} \right)}\right)^\frac{1}{q}, \quad q \to \infty,
            \]
            where $\Gamma$ denotes the Euler Gamma function.
	\end{abstract}
	
	\maketitle

	
	\section{Introduction}

        Let $\D$ and $\T$ be the open unit disk and circle of $\C$, respectively. Given a function $f$ and $0 \leq r < 1$, define the dilation $f_r (z) = f(rz)$.
        
        If $p$ is a positive exponent, we say that a holomorphic function $f$ belongs to the Hardy space $H^p$ if
            \[
                \| f \|_{p}^p = \sup_{0 \leq r < 1} \left \{ \dfrac{1}{2\pi} \int_0^{2\pi} |f_r(e^{it})|^p \, dt \right \}< \infty.
            \]
            Similarly, the space $H^\infty$ is introduced as the set of all bounded analytic functions on $\D$. Let
            \[
                \| f \|_\infty = \sup \{ |f(z)| \, : \, z \in \D \}.
            \]
            
        Subharmonicity of $|f|^p$ implies that the above integral means are increasing functions with respect to $r$. As a consequence of two classical theorems of Fatou \cite{MR1555035} and F. and R. Nevanlinna \cite{FRNevanlinna}, if $f \in H^p$ then its radial limits exist almost everywhere on $\T$ and define an $L^p (\T)$ function. See also \cite{FRieszMathZ}. With the minor abuse of notating these radial limits as $f(e^{it})$, $f_r$ converges to $f$ in the $L^p (\T)$ topology when $r \to 1^-$. In particular, we have that
            \begin{equation} \label{eqn:HpNorm}
                \| f \|_p^p = \dfrac{1}{2\pi} \int_0^{2\pi} |f(e^{it})|^p \, dt.
            \end{equation}
            Actually, when $p \geq 1$ we can recover the values of $f$ in $\D$ by means of the Poisson transform of its boundary values. Thus the identification
            \[
                H^p = \left \{ f \in L^p (\T) \, : \, \widehat{f} (k) = 0, \forall k < 0 \right\},
            \]
            where $\big(\widehat{f} (k) \big)_{k \in \Z}$ denotes the sequence of Fourier coefficients of $f$, holds for all $p \geq 1$.
            
        We refer the reader to \cite{MR268655} and \cite{MR1669574} for further information regarding Hardy spaces.

        Another consequence of subharmonicity is the (sharp) pointwise bound $|f(0)| \leq \| f \|_{p}$. Consequently, the \emph{backward shift operator}
            \[ 
                \mathcal{B}f(z) = \left \{ \begin{array}{lc}
                    \dfrac{f(z) - f(0)}{z}, & \quad z \neq 0, \\
                    f'(0), & \quad z = 0. 
                \end{array}\right.
            \]
            defines a bounded linear operator from $H^p$ to $H^q$ when $p \geq q > 0$. Let $C_{p,q}$ denote the precise value of this norm. In the case that $p = q$, we will simply write $C_p$.

            It is plain that $C_{p,q} \geq 1$ for every pair $p \geq q$. In the case that $p = 2 \geq q$, Hölder's inequality and Parseval's identity yield
            \[
                \| \mathcal{B} f \|_q \leq \| \mathcal{B} f \|_2 \leq \| f \|_2
            \]
            and thus $C_{2,q} = 1$. When $q < 2$, equality is possible if and only if $f = \mu I$ for $\mu \in \C$ and an inner function $I$ with $I(0) = 0$. Nevertheless, the case $p = 2$ is a truly unique case in which the Hilbert space structure allows us to solve the problem straight away. In fact, $L^2 (\T)$ is the unique (up to a constant multiple of the norm) Banach function space such that $\mathcal{B}$ is a contractive operator from its Hardy class into itself. See \cite[Theorems~1.1~and~1.2]{MR4643433} for the precise statement of this fact. Therefore, we will exclude the case $p = 2$ from our analysis. 

            The triangle inequality yields that $C_{p} \leq 2$ when $p \geq 1$. In this range, if we think about $\mathcal{B}$ as the restriction on $H^p$ of the operator
            \[
                T(F) = (F - \widehat{F}(0)) \overline{z}, \quad F \in L^p (\T),
            \]
            then the Riesz--Thorin interpolation theorem implies that $C_p \leq 2^\frac{|p-2|}{p}$ for every $p \geq 1$. This was noticed by Ferguson \cite{MR3770837} (see \cite{MR1055074, MR4553602} as well), who also showed that $C_\infty = 2$ and that $C_1 \leq 1.71$.

            In 2024, Brevig and Seip \cite{MR4796279} proved that $C_1 = \frac{2}{\sqrt{3}}$. Furthermore, $\| \mathcal{B} f \|_1 = \frac{2}{\sqrt{3}} \| f \|_1$ if and only if
                \begin{equation} \label{eqn:ExtremalsBrevigSeip}
                    f(z) = \mu \left( \dfrac{\sqrt{3} + I(z)}{\sqrt{3} - I(z)} \right)^2,
                \end{equation}
                where $\mu \in \C$ and $I$ is an inner function with $I(0) = 0$. Later, it was shown in \cite{bampouras2026normbackwardshifth4} that $C_4^4 = \varphi$, where $\varphi = \frac{1 + \sqrt{5}}{2}$, and that the unique extremals are functions of the form
                \begin{equation} \label{eqn:Extremalsp=4}
                    f(z) = \mu \left( J(z) - \sqrt{\dfrac{1}{2\varphi}}\right),
                \end{equation}
                where $J$ is inner and $J(0) = \sqrt{\frac{\varphi}{2}}$. Composing with a suitable disk automorphism, functions of the form \eqref{eqn:Extremalsp=4} can be expressed as
                \begin{equation} \label{eqn:Extremalsp=4Rewritten}
                    f(z) = \mu \dfrac{\sqrt{\frac{2}{2\varphi+1}} - I(z)}{2 - \sqrt{2\varphi} I(z)},
                \end{equation}
                for an inner function $I$ with $I(0) = 0$.

            It is worth mentioning that none of the above sharp inequalities are useful when trying to interpolate between them. The norm of $T$ on $L^p(\T)$ is known to be equal to
                \[
                    \max_{0 < x < 1} \left \{ \left(x^{p-1} + (1 - x)^{p-1}\right)^\frac{1}{p} \left( x^\frac{1}{p-1} + (1 -x)^\frac{1}{p-1} \right)^{1 - \frac{1}{p}}\right\}, \quad \mbox{when } 1 < p < \infty,
                \]
                and to 2 when $p \in \{1, \infty\}$. See \cite{MR1086705, MR3440072} for the real-valued functions and \cite{MR2577869, MR4553602} for the general case. In particular,
                \[
                    C_1 < 2 = \| T \|_1 \quad \mbox{ and } \quad C_4 < \sqrt[4]{1 + \dfrac{2}{\sqrt{3}}} = \| T \|_4,
                \]
                and therefore the extension $T$ cannot be used to deduce the holomorphic bounds. Another possibility of lifting $\mathcal{B}$ to $L^p (\T)$ is by means of the Riesz projection. Recall that the Riesz projection $P_+$ is defined as the orthogonal projection of $L^2(\T)$ onto $H^2$, and extends to a bounded linear operator from $L^p (\T)$ onto $H^p$ for all $1 < p < \infty$ \cite{MRiesz} (see also \cite{MR37394,MR1573962} or the recent preprint \cite{brevig2026simpleproofrieszprojection} for an alternative simple proof). Thus we would have that
                \[
                    C_{p_\theta} \leq ( \| P_+ \|_{p_1} C_{p_1})^\theta ( \| P_+ \|_{p_2} C_{p_2})^{1-\theta}
                \]
                for $\frac{1}{p_\theta} = \frac{\theta}{p_1} + \frac{1 - \theta}{p_2}$ with $p_1, p_2 > 1$ and $0 < \theta < 1$. However, any estimate of this kind is bound to be unsatisfactory because of the intrinsic relation between $\mathcal{B}$ and $P_+$.

            Indeed, write $\mathcal{B}^1 = \mathcal{B}$ and for every $n \geq 2$ define
                \[
                    \mathcal{B}^n = \mathcal{B}^{n - 1} \circ \mathcal{B}. 
                \]
                Proceeding as before, let $C_{p,q,n}$ be the norm of $\mathcal{B}^n : H^p \to H^q$. Then, we will have the following:

            \begin{propA} \label{prop:IteratesRiesz}
                Let $p \geq 1$ and $p \geq q > 0$. Then, we have that the sequence $( C_{p,q,n} )_{n \geq 1}$ is non-decreasing. Furthermore,
                    \begin{equation} \label{eqn:IteratesRiesz}
                        \sup_{n \geq 1} \{ C_{p,q,n} \} = \| P_+ \|_{p \to q}.
                    \end{equation}
            \end{propA}

            Note that \eqref{eqn:IteratesRiesz} holds even when $P_+$ is not bounded, since in this case the sequence $(C_{p,q,n})_{n \geq 1}$ will be divergent. A proof of this result, which could be considered as mathematical folklore, will be included in Section~\ref{sec:CriticalExponents} for the sake of completeness.

            The computation of the norm of the Riesz projection is a problem that has attracted the attention of the experts. When $p = q > 1$, Hollenbeck and Verbitsky \cite{MR1780482} proved that
                \begin{equation} \label{eqn:NormRieszp}
                    \| P_+ F \|_p \leq \dfrac{1}{\sin \left( \frac{\pi}{p}\right)} \| F \|_p, \quad \quad F \in L^p (\T).
                \end{equation}
                The inequality $\| P_+ \|_{p} \geq \frac{1}{\sin \left( \frac{\pi}{p}\right)}$ was already shown by Gohberg and Krupnik \cite{MR236774} (see also the later translation \cite{MR2681872}), so $\| P_+ \|_{p} = \frac{1}{\sin \left( \frac{\pi}{p}\right)}$, $1 < p < \infty$.
                
            When $p > q$, very little is known beyond a specific range of exponents. In 2018, Brevig, Ortega-Cerdà, Seip and Zhao \cite{MR3858278} proposed four conjectures on contractive inequalities in Hardy spaces and provided strong evidence in their favor. Their work has since inspired a fruitful line of research and numerous subsequent publications, such as \cite{MR4472587, MR5015611, MR4275085, MR4705691}. In turn, Kulikov's paper \cite{MR4472587}, together with the work of Nicola and Tilli \cite{MR4480144}, has prompted further developments; see, for example, \cite{brevig2025contractivehardylittlewoodinequalitiesdirichlet, MR4693225, MR4580699, MR4655699, MR4929479, MR4689542}. One of the four conjectures in \cite{MR3858278} states that
                \begin{equation} \label{eqn:CriticalExponentRiesz}
                    \| P_+ F \|_{\frac{4}{p^\ast}} \leq \| F \|_p, \quad F \in L^p (\T),
                \end{equation}
                where $p^\ast$ is the Hölder conjugate exponent of $p > 1$. When $p = \infty$, \eqref{eqn:CriticalExponentRiesz} was proved by Marzo and Seip \cite{MR2793046}; and it still holds if $p = 1$ when considering $\| \cdot \|_0$ as the geometric mean of $P_+ F$ \cite{MR5015611}. Recently, Fu and Li \cite{fu2026contractivityrieszprojection} have settled \eqref{eqn:CriticalExponentRiesz} in the whole range. We will inspect their proof later in Section~\ref{sec:CriticalExponents}, as we will need it to completely characterize the extremal functions of $\mathcal{B}$ and its iterates in the region $0 < q \leq \frac{4}{p^\ast}$ (Corollary~\ref{coro:ContractiveRange}). Further inequalities for $P_+$ can be found in \cite{MR1980300, MR4009386, MR4721797, MR4864890, MR3004089}.

             The main goal of this manuscript is to deepen our understanding of the backward shift operator. Our first result can be summarized as follows:  

            \begin{theo} \label{thm:Existence}
                Let $0 < q \leq p < \infty$. Then, $\mathcal{B} : H^p \to H^q$ is a norm-attaining operator.

                When $q < \infty$, $\mathcal{B} : H^\infty \to H^q$ is norm-attaining as well.
            \end{theo}

            Actually, we will provide further qualitative properties of the extremal functions. These properties will vary depending on the exponents $p$ and $q$.

            The simplest scenario is the one when $\mathcal{B}$ is contractive. In this case, we will be able to apply \eqref{eqn:CriticalExponentRiesz}  and provide a complete answer for $\mathcal{B}$ and its iterates.
            
            \begin{coro} \label{coro:ContractiveRange}
                Let $1 < p \leq \infty$ and $n \geq 1$. Then $C_{p,q,n} = 1$ if and only if $q \leq \frac{4}{p^\ast}$. When $(p,q) \neq (2,2)$, $\| \mathcal{B}^n f \|_q = \| f \|_p$ is possible in this range if and only if $f = \mu I$, where $\mu \in \C \setminus \{0\}$ and $I$ is an inner function with
                    \[
                        I(0) = I'(0) = \ldots = I^{(n-1)} (0) = 0.
                    \]
            \end{coro}

            When $p = \infty$ and $4 < q < \infty$, we will show that all the extremals are generated by a unique (after a suitable normalization) disk automorphism, and that $C_{\infty, q}$ can be completely determined by its zero.
            
            \begin{theo} \label{thm:CInftyQ}
        		For $4 < q < \infty$, there exists a unique $a_q \in (0,1)$ such that every extremal function $f$ for $\mathcal{B} : H^\infty \to H^q$ can be written as
                    \begin{equation} \label{eqn:ExtremalsInfty}
                        f(z) = \mu \dfrac{a_q - I(z)}{1 - a_q I(z)}, \quad z \in \D,
                    \end{equation}
                    where $\mu \in \C \setminus \{ 0\}$ and $I$ an inner function with $I(0) = 0$. Conversely, every function of the form \eqref{eqn:ExtremalsInfty} is extremal.
                    
                In particular,
            		\[
                        C_{\infty,q}^q = \dfrac{1-a_q^2}{2\pi} \int_{0}^{2\pi} |e^{it} -a_q|^{q-2} \, dt.
                    \]
        	\end{theo}

            In the case that $p < \infty$, a much more delicate analysis will be needed. Given a parameter $\lambda$, we will consider the least superharmonic majorant $U_\lambda$ of
                \begin{equation} \label{eqn:FunctionV}
                    V_\lambda (z) = |z - 1|^q - \lambda |z|^p, \quad z \in \C.
                \end{equation}
                Then, we will deduce the following:
            
            \begin{theo} \label{thm:Structurep}
                Let $\infty > p \geq q > \max \left \{ \frac{4}{p^\ast}, 0\right\}$. Let $\Lambda_{p,q}$ be the set of maximizers of the function
                \[
                    (0, \infty) \ni \lambda \mapsto \lambda^\frac{q}{p-q} U_\lambda (1).
                \]
                When $p = q$, let $\Lambda_{p,p} = \{ C_p^p\}$ instead.
                Then, the following statements are equivalent:
                    \begin{enumerate}
                        \item A function $f$ is extremal for $\mathcal{B} : H^p \to H^q$.

                        \item There exists $\lambda \in \Lambda_{p,q}$, $\mu \in \C \setminus \{0\}$ and an inner function $I$ with $I(0) = 0$ such that
                            \begin{equation} \label{eqn:Extremals}
                                f = \mu \Phi_\lambda \circ I, 
                            \end{equation}
                            where $\Phi_\lambda \in H^\infty$ is the universal covering map of the connected component of $\C \setminus \supp \Delta U_\lambda$ containing 1 with $\Phi_\lambda (0) = 1$ and $\Phi_\lambda'(0) > 0$.
                    \end{enumerate}
            \end{theo}

            Recall that the canonical factorization \cite[Theorem~2.8]{MR268655} says that every function $f \in H^p$ that is not identically zero can be written as
                \[
                    f = B S O,
                \]
                where $B$, $S$ and $O$ are a Blaschke product, a singular inner function and an outer function, respectively. When $p > 2$ and $q > \frac{4}{p^\ast}$, the following fact about the factorization of the generators can be deduced.

            \begin{coro} \label{coro:Factorization}
                Let $p \geq q > \max \{\frac{4}{p^\ast}, 2 \}$ and $\lambda \in \Lambda_{p,q}$. Then, there exists a Blaschke product $B_\lambda$ with simple zeroes and an outer function $O_\lambda$ with $\frac{1}{O_\lambda} \in H^\infty$ such that
                    \[
                        \Phi_\lambda (z) = B_\lambda (z) O_\lambda (z), \quad z \in \D.
                    \]
                    When $p = q \geq 3$, $B_\lambda$ is a disk automorphism and $\Phi_\lambda$ is univalent.
            \end{coro}

            Despite all these qualitative facts regarding the extremal functions for $C_{p,q}$, we are only able to find the exact value for a reduced list of pairs $(p,q)$. Instead, we will provide the following approximation when $p = \infty$:

            \begin{theo} \label{thm:Asymptotic}
                If $4 < q < \infty$, then
                    \[
                        1 < \dfrac{C_{\infty,q}}{2 \left( 1 - \frac{1}{q} \right)\left( \frac{\Gamma \left( \frac{q-1}{2}\right)}{\sqrt{\pi} (q-1) \Gamma \left( \frac{q}{2} \right)} \right)^\frac{1}{q}} < 2^\frac{1}{4}.
                    \]
                    Furthermore,
                    \[
                        \lim_{q \to \infty} \dfrac{C_{\infty,q}}{2 \left( 1 - \frac{1}{q} \right)\left( \frac{\Gamma \left( \frac{q-1}{2}\right)}{\sqrt{\pi} (q-1) \Gamma \left( \frac{q}{2} \right)} \right)^\frac{1}{q}} = 1.
                    \]
            \end{theo}

            The paper is organized as follows. Section~\ref{sec:CriticalExponents} includes a complete solution for the contractivity of $\mathcal{B} : H^p \to H^q$ when $0 < q \leq \frac{4}{p^\ast}$. The case $p = \infty$ and $q > 4$ is treated in Section~\ref{sec:p=infty}. Section~\ref{sec:Auxiliary} includes the construction of the least superharmonic majorant $U_\lambda$ of the function $V_\lambda$ defined in \eqref{eqn:FunctionV}, the properties of the difference set $\{ U_\lambda > V_\lambda\}$ and brief account about universal covering maps. Finally, Section~\ref{sec:PNeqInfty} covers the case $\frac{4}{p^\ast} < q \leq p < \infty$. 

        \subsection*{Notation}

            We will use the convention
                \[
                    \sgn (x) = \left \{ \begin{array}{cc}
                        \frac{x}{|x|} & \mbox{if } x \neq 0,  \\
                        0 & \mbox{ if } x = 0. 
                    \end{array} \right.
                \]
            
        \subsection*{AI statement}

            This work has been carried out with assistance of ChatGPT~6.1~Sol (OpenAI) and Claude~Opus~5.5 (Anthropic).
            
            The initial purpose of this project was twofold. On the one hand, one goal was to explore the contractivity  of $\mathcal{B}^n : H^p \to H^\frac{4}{p^\ast}$ as a possible way of deducing \eqref{eqn:CriticalExponentRiesz} as an application of Proposition~\ref{prop:IteratesRiesz}. Once the work of Fu and Li \cite{fu2026contractivityrieszprojection} was released on the arXiv, the converse argument yielded Corollaries~\ref{coro:ContractiveRange} and \ref{coro:ExtremalsRiesz} (see \cite{marín2026extremizerscontractiverieszprojections} for an independent discovery of this last result). The use of Cesàro means in the proof of Proposition~\ref{prop:IteratesRiesz} is the unique AI suggestion (in addition to Fu and Li's function \eqref{eqn:FuLiFunction}) to this goal and has the sole purpose of covering the case $p = \infty$ where trigonometric polynomials are not dense.

            On the other hand, this project has to be understood as a natural continuation of \cite{MR4796279} and \cite{bampouras2026normbackwardshifth4}. Although calculating $C_p$ for all $p$ seemed out of reach, several unpublished conjectures emerged during the discussions that ultimately led to \cite{bampouras2026normbackwardshifth4}. In particular, the existence of extremal functions and the uniqueness of their generators (in the sense of \eqref{eqn:ExtremalsBrevigSeip} and \eqref{eqn:Extremalsp=4Rewritten}) was expected. It is here where LLM's played a substantial role. On October 19, ChatGPT~6.1 Sol introduced the function $V_\lambda$ defined in \eqref{eqn:FunctionV} as a way to prove existence and uniqueness of generators when $p = q$ and $1 \leq p < \infty$. When asked about its inspiration, it claimed to be based on Cole's minorant principle (see \cite[Theorem~8.3]{MR521440}), developed further by Hollenbeck, Kalton and Verbitsky. In fact the function appears, in a slightly different context, in \cite[p.~239]{MR1980300}. A digestion of the proof showed that most of the results could be extended to the case $0 < p < 1$, and when $q \neq p$. The case $p = \infty$ was the last one to be considered, also with the assistance of ChatGPT.

            All the proofs have been distilled, simplified and written in their final form by the authors.

        \subsection*{Acknowledgments}

            The authors are grateful to O.F. Brevig and K. Seip for the discussions about the problem. In particular, they referred us to \cite{MR1086705}, \cite{MR2577869} and \cite{MR4553602} where the norm of $T$ on $L^p(\T)$ can be found.

            The first author is supported by Grant 354537 of the Research Council of Norway.

            The second author was supported by the Research Council of Finland, project no. 371637. They are a member of the Finnish Centre of Excellence in Randomness and Structures.

            The work of the third author was partially supported by the grants PID2024-160326NA-I00 and PID2025-168349NB-I00 from the Spanish Ministry of Science and Innovation, and CIGE/2026/195 by the Conselleria d'Educació, Cultura i Universitats, Generalitat Valenciana.

        \section{Critical exponents for the backward shift and its iterates} \label{sec:CriticalExponents}

            We will start this section by deducing the following corollary of \cite[Theorem~1.1]{fu2026contractivityrieszprojection}, which settles in the affirmative a conjecture from \cite{MR5015611}. During the elaboration of this manuscript, the authors have been aware that the following result has also been independently deduced (and extended to the setting of several variables) by Castaño Marín \cite[Theorem~1]{marín2026extremizerscontractiverieszprojections}.

            \begin{coro} \label{coro:ExtremalsRiesz}
                Let $1 < p \leq \infty$. Consider $0 < q \leq \frac{4}{p^\ast}$ with $(p,q) \neq (2,2)$. Then $\| F \|_p = \| P_+ F\|_{q}$ holds for $F \in L^p (\T)$ if and only if $F$ is a constant multiple of an inner function.
            \end{coro}

            \begin{proof}
                The case $p = \infty$ was already shown in \cite[Theorem~6]{MR5015611}. Assume then that $p < \infty$ and $q = \frac{4}{p^\ast}$. Without loss of generality, let $F \in L^p(\T)$ with $\| F \|_p = \| P_+ F \|_{\frac{4}{p^\ast}} = 1$. Then, there exists $g \in H^p$ with $g(0) = 0$ such that
                    \[
                        F = P_+ F + \overline{g},
                    \]
                    in $\T$. As shown in \cite[Lemma~2.1]{fu2026contractivityrieszprojection}, the function
                    \begin{equation} \label{eqn:FuLiFunction}
                        G(\zeta) = \inf_{a > 0} \left \{ \dfrac{4}{p p^\ast} \dfrac{|a^2 + \zeta|^p}{a^p} + 1 - \dfrac{4}{pp^\ast} - a^\frac{4}{p^\ast}\right \}
                    \end{equation}
                    is subharmonic. Actually, it is strictly subharmonic in $\C \setminus \{0\}$ since their proof shows it is smooth and $\Delta G > 0$ in this region \cite[pp. 6--7]{fu2026contractivityrieszprojection}. Thus, the function $G \circ (P_+ F \cdot g)$ is subharmonic and
                    \[
                        0 = G(0) \leq \dfrac{1}{2\pi} \int_0^{2\pi} G \big( P_+F(re^{it}) g(re^{it}) \big) \, dt, \quad 0 < r < 1,
                    \]
                    but choosing $a = |P_+ F(re^{it})|$ we deduce
                    \[
                        \lim_{r \to 1^-} \dfrac{1}{2\pi} \int_0^{2\pi} G \big( P_+F(re^{it}) g(re^{it}) \big) \, dt \leq \dfrac{4}{p p^\ast} \| F \|_p^p + 1 - \dfrac{4}{p p^\ast} - \| P_+ F \|_{\frac{4}{p^\ast}}^{\frac{4}{p^\ast}} = 0,
                    \]
                    so $G \circ (P_+F \cdot g)$ is harmonic. Then $\big (\Delta G \circ (P_+F \cdot g) \big) |(P_+F \cdot g)'|^2=0$, and this forces that $P_+ F \cdot g = 0$ everywhere in $\D$. Since $\| P_+ F \|_{\frac{4}{p^\ast}} \neq 0$, we have that $F = P_+ F$. In other words, $F \in H^p$ and the fact that $\| F \|_p = \| F \|_{\frac{4}{p^\ast}} = 1$ yields that $F$ must be inner.

                When $q < \frac{4}{p^\ast}$, contractivity and Hölder's inequality yield that
                    \[
                        \| P_+ F \|_{q} \leq \| P_+ F \|_{\frac{4}{p^\ast}} \leq \|F \|_p
                    \]
                    so $F = P_+F$ and $|P_+F|$ is constant almost everywhere if $\| P_+ F \|_q = \| F \|_p$. This concludes the proof.
            \end{proof}

            The fact that $\| P_+ \|_{p \to q} > 1$ when $q > \frac{4}{p^\ast}$ was already observed in \cite{MR3858278}. This and \cite[Theorem~1.1]{fu2026contractivityrieszprojection} mean that the \emph{critical exponent} of $P_+$ on $L^p(\T)$ is equal to $\frac{4}{p^\ast}$. Once this is known, we are able to settle when $\mathcal{B}$ and its iterates are contractive.
            
            \begin{proof}[Proof of Proposition~\ref{prop:IteratesRiesz}]
                Let $n \geq 1$ and $f \in H^p$. Then $\mathcal{B}^n f = \mathcal{B}^{n+1} (zf) = P_+ (\overline{z}^n f)$, so $C_{p,q,n}$ is non-decreasing with respect to $n$ and $C_{p,q,n} \leq \| P_+ \|_{p \to q}$.

                To see the other inequality, we split the proof in three cases. If $q = \infty$, a classical work of Landau \cite{Landau} (see also \cite[Exercise~8.8]{MR268655}) yields that
                    \[
                        C_{\infty, \infty, n} \geq \dfrac{1}{\pi} \log n + O(1), \quad n \to \infty.
                    \]
                    Similarly, when $p = q = 1$,
                    \[
                        C_{1,1,n} \geq \dfrac{\| \mathcal{B}^n( z^n K_n) \|_1}{\| z^n K_n \|_1} = \dfrac{1}{\pi} \log n + O(1), \quad n \to \infty,
                    \]
                    where $K_n (z) = \sum_{j = -n}^n \left( 1 - \frac{|j|}{n+1} \right) z^j$ is the Fejér kernel. Identity \eqref{eqn:IteratesRiesz} holds in both cases.

                Now, assume that $q < p$ or $p = q \not \in \{1, \infty \}$. Since $K_n (z) \geq 0$ and $\frac{1}{2\pi} \int_0^{2\pi} K_n (e^{it}) \, dt = 1$, the Cesàro means of an $F \in L^p(\T)$,
                    \[
                        \sigma_n F (z) = \sum_{j = -n}^n \left(1 - \dfrac{|j|}{n+1} \right) \widehat{F}(j) z^j = \dfrac{1}{2\pi} \int_0^{2\pi} F(e^{it}) K_n (ze^{-it}) \, dt,
                    \]
                    satisfy that $\| \sigma_n F \|_p \leq \| F \|_p$ by Minkowski's inequality. Also, \cite[Theorem~2]{MR1575973} guarantees that $\sigma_n g \to g$ when $n \to \infty$ in $H^r$ when $r > \frac{1}{2}$ and $g \in H^r$.
                    
                    Define $f_n = z^n \sigma_n F$ so that $\mathcal{B}^n f_n = P_+ \sigma_n F = \sigma_n P_+ F$. Then, if $ \| F \|_p \neq 0 \neq \| \sigma_n F \|_p$, we have that
                    \[
                        \dfrac{\| \sigma_n P_+  F \|_q}{\| F \|_p} \leq \dfrac{\| P_+ \sigma_n F \|_q}{\| \sigma_n F\|_p} = \dfrac{\| \mathcal{B}^n f_n \|_q}{\| f_n \|_p} \leq \sup_{N \geq 1} \{ C_{p,q,N} \}.
                    \]
                    The proof concludes by observing that $P_+F \in H^r$ for some $r > \frac{1}{2}$ (because of \eqref{eqn:NormRieszp} or the weak-type (1,1) continuity of $P_+$ \cite[Section~II.2.4]{MR290095}) with $r \geq q$.
            \end{proof}

            \begin{proof}[Proof of Theorem~\ref{thm:Existence} (for $q \leq \frac{4}{p^\ast}$) and Corollary~\ref{coro:ContractiveRange}]
                Taking into account Proposition~\ref{prop:IteratesRiesz}, it is enough to check contractivity for $n = 1$.

                If $p = \infty$, define $f_\varepsilon(z) = \frac{\varepsilon - z}{1 - \varepsilon z}$, $0 < \varepsilon < 1$. It is clear that $\| f_\varepsilon \|_\infty = 1$ and that
                \[
                    \| \mathcal{B} f_\varepsilon \|_q^q = (1 - \varepsilon^2)^q \left \| \dfrac{1}{(1 - \varepsilon z)^\frac{q}{2}} \right \|_2^2 = 1 + \dfrac{q (q-4)}{4} \varepsilon^2 + O(\varepsilon^4), \quad \varepsilon \to 0^+,
                \]
                so $C_{\infty, q} > 1$ if $q > 4$. When $p < \infty$, consider instead
                \[
                    f_\varepsilon (z) = \frac{2 - p}{p} \varepsilon + z + \varepsilon z^2
                \]
                so that $\mathcal{B} f_\varepsilon (z) = 1 + \varepsilon z$. On the one hand,
                \[
                    \| \mathcal{B} f_\varepsilon \|_q^q = 1 + \dfrac{q^2}{4} \varepsilon^2 + O(\varepsilon^4), \quad \varepsilon \to 0^+.
                \]
                On the other hand,
                \begin{equation} \label{eqn:CounterexampleContractive}
                    \| f_\varepsilon \|_p^p = \left \| 1 + \varepsilon \left( z + \dfrac{2-p}{p} \overline{z}\right) \right\|_p^p = 1 + (p-1) \varepsilon^2 + O(\varepsilon^4), \quad \varepsilon \to 0^+.
                \end{equation}
                Thus, $C_{p,q} > 1$ if $\frac{q}{4} > \frac{p-1}{p} = \frac{1}{p^\ast}$.

                If $q \leq \frac{4}{p^\ast}$, then
                    \[
                        \| \mathcal{B}^n f \|_q = \| P_+ (\overline{z}^n f) \|_q \leq \| \overline{z}^n f \|_p = \| f \|_p, \quad \forall f \in H^p.
                    \]
                    Furthermore, equality is possible if and only if $\overline{z}^nf$, $z \in \T$, is a multiple of an inner function by Corollary~\ref{coro:ExtremalsRiesz}. This finishes the proof.
            \end{proof}

            \begin{rem}
                Observe that \eqref{eqn:CounterexampleContractive} shows that, when $0 < p \leq 1$, there is no $q > 0$ such that $C_{p,q} = 1$.
            \end{rem}

    \section{The case $p=\infty > q > 4$} \label{sec:p=infty}
        	
        	\begin{proof}[Proof of Theorems~\ref{thm:Existence} (for $4< q < \infty = p$) and \ref{thm:CInftyQ}]
        		Let $a \in (0,1)$ and let $H_a :\D \to \R$ be the harmonic function with boundary values $H_a(z)=|z-a|^q$, $z \in \T$. Since $|z-a|^q$ is subharmonic on $\D$, $V_a(z) = H_a (z) - |z - a|^q$ is positive on $\D$.
                
                Let $f \in H^\infty$ with $\| f \|_{\infty}\leq1$ and $|f(0)|=a$. Without loss of generality, assume that $f(0) = a$ by considering a rotation if necessary. Then the function $H_a \circ f$ is harmonic. Thus, for every $0 < r < 1$ we will have that
                    \begin{eqnarray*}
                        H_a(a) - \dfrac{1}{2\pi}\int_{0}^{2\pi}|f(re^{it}) -a|^q \, dt & = &  \dfrac{1}{2\pi}\int_{0}^{2\pi} \big( H_a \big(f(re^{it}) \big)-|f(re^{it})-a|^q\big) \, dt \\
                            & = & \dfrac{1}{2\pi} \int_{0}^{2\pi} V_a \big(f(re^{it}) \big) \, dt >0,
                    \end{eqnarray*}and thus, taking limits when $r\to 1$,
                	\begin{equation}\label{Unorm}
                        \| \mathcal{B} f \|_q^q \leq H_{f(0)}\big (f(0) \big ). 
                	\end{equation}
                    
        		Let us notice that equality above holds if and only if $V_a \big(f(z) \big)=0$ for almost every $z \in \T$, or equivalently $|f(e^{it})| = 1$ almost everywhere, which are the inner functions.
                
                By the Poisson formula we also have that 
        		      \begin{equation} \label{eqn:Poisson}
                        H_a (a) = \dfrac{1-a^2}{2\pi} \int_{0}^{2\pi} |e^{it}-a|^{q-2} \, dt.
                    \end{equation}
        		      To finish the proof it suffices to show that the function $G(a)=H_{a}(a)$, $a\in[0,1)$ has a unique maximum. Note that $G(0) = 1$ and $\lim_{a \to 1} G(a)=0$. Then, there exists a maximum in $(0,1)$ because $C_{\infty, q} > 1$. This maximum must be a critical point of $G$.

                Write
                    \[
                        M_q(a) = \dfrac{1}{2\pi} \int_0^{2\pi} |e^{it} - a|^{q} \, dt = \dfrac{1}{2\pi} \int_0^{2\pi} |1 - a e^{it}|^{q} \, dt = \dfrac{1}{2\pi} \int_0^{2\pi} (1 + a^2 - 2a\cos t)^\frac{q}{2} \, dt.
                    \]
                    On the one hand, differentiating under the integral sign gives
                    \[
                        a M_{q}'(a) = \dfrac{q}{2} \big( M_{q} (a) - G(a) \big)
                    \]
                    and hence
                    \[
                        G(a) = M_{q} (a) - \dfrac{2}{q} a M_{q}'(a).
                    \]
                    
                On the other hand, the Hardy-Stein identity \cite[Theorem~2.18]{MR3154590} (or the original reference \cite[p.~243]{MR1573962})
                    \[
                        \dfrac{d}{dr} \left( \dfrac{1}{2\pi} \int_0^{2\pi} |f(re^{it})|^q \, dt \right) = \dfrac{q^2}{2r} \int_{r\D} |f'(z)|^2 |f(z)|^{q-2} \, dA(z),
                    \]
                    where $dA$ denotes the normalized area measure of $\D$ and $0 < r < 1$, provides that 
                    \[
                        a M_{q}'(a) = q^2 \int_0^a r M_{q-2} (r) \, dr,
                    \]
                    so
                    \[
                        G(a) = M_{q} (a) - 2q \int_0^a r M_{q-2} (r) \, dr
                    \]
                    and
                    \[
                        G'(a) = \dfrac{2q}{a} \left( \dfrac{q}{2} \int_0^a r M_{q-2}(r) \, dr - a^2 M_{q-2}(a) \right).
                    \]
                    Consequently,
                    \[
                        \sgn G'(a) = \sgn \left( \dfrac{q}{2} - \dfrac{a^2 M_{q-2} (a)}{\int_0^a r M_{q-2}(r) \, dr}\right).
                    \]

                We will show that this last function is monotonic. By Hardy's convexity theorem \cite[Theorem~1.5]{MR268655}, $\log M_{q-2}(a)$ is a convex function of $\log a$. In fact, it is strictly convex: Parseval's identity applied to $(1 - az)^{\frac{q-2}{2}}$ gives
                    \[
                        M_{q-2}(a) = \sum_{n \geq 0} \binom{\frac{q-2}{2}}{n}^2 a^{2n}, \quad 0 \leq a < 1,
                    \]
                    so $x \mapsto \log M_{q-2}(e^x)$ is the logarithm of a sum of exponentials $e^{2nx}$ with non-negative coefficients, at least two of which are non-zero. Such a function is strictly convex by the Cauchy--Schwarz inequality. Therefore
                    \[
                        \log \left( \dfrac{M_{q-2} (r)}{M_{q-2}(a)} \right) > \dfrac{a M_{q-2}'(a)}{M_{q-2}(a)} \log \left( \dfrac{r}{a}\right), \quad 0 < r < a,
                    \]
                    and then
                    \begin{equation} \label{eqn:HardyConvexity}
                        \int_0^a r M_{q-2}(r) \,dr > M_{q-2}(a) \int_0^a r \left( \dfrac{r}{a} \right)^\frac{a M_{q-2}'(a)}{M_{q-2}(a)} \, dr = \dfrac{a^2 M_{q-2}(a)}{2 + \frac{a M_{q-2}'(a)}{M_{q-2}(a)}}.
                    \end{equation}

                A direct computation shows that
                    \[
                        \dfrac{d}{da} \left( \dfrac{a^2 M_{q-2} (a)}{\int_0^a r M_{q-2}(r) \, dr}\right) = \dfrac{a M_{q-2} (a)}{\int_0^a r M_{q-2}(r) \, dr} \left( 2 + \frac{a M_{q-2}'(a)}{M_{q-2}(a)} - \dfrac{a^2 M_{q-2} (a)}{\int_0^a r M_{q-2}(r) \, dr} \right),
                    \]
                    which is positive by \eqref{eqn:HardyConvexity}. 
                
                Summing up, $G'$ can change its sign only once, so there is a unique maximizer of \eqref{eqn:Poisson}.
        	\end{proof}

            \begin{rem}
                There is an alternative (and shorter) way to check that there is a unique maximizer of \eqref{eqn:Poisson} only by means of the binomial series, but the developed method allows us to approximate $a_q$. Indeed, for that point we have that
                    \[
                        0 = -2a_q M_{q-2} (a_q) + (1 - a_q^2) M_{q-2}'(a_q),
                    \]
                    so $\frac{a_q M_{q-2}'(a_q)}{M_{q-2} (a_q)} = \frac{2a_q^2}{1 - a_q^2}$; and
                    \[
                        \dfrac{q}{2} = \dfrac{a_q^2 M_{q-2} (a_q)}{\int_0^{a_q} r M_{q-2}(r) \, dr}.
                    \]
                    The log-convexity bound provides that $\frac{2a_q^2}{1 - a_q^2} > \frac{q-4}{2}$.

                On the other hand, we always have that
                    \[
                        \dfrac{aM_{q-2}'(a)}{M_{q-2}(a)} = \dfrac{q-2}{2} \left( 1 - (1 - a^2) \dfrac{M_{q-4}(a)}{M_{q-2}(a)}\right) < \dfrac{q-2}{2}.
                    \]

                Summing up, we have that
                    \[
                        \dfrac{q-4}{2} < \dfrac{2a_q^2}{1 - a_q^2} < \dfrac{q-2}{2}.
                    \]
                    Equivalently, $\sqrt{\frac{q-4}{q}} < a_q < \sqrt{\frac{q-2}{q+2}}$. This shows that $a_q \to 1$ when $q \to \infty$, coherent with Ferguson's solution for $C_{\infty}$ \cite{MR3770837}. In fact, we will use this lower bound to prove Theorem~\ref{thm:Asymptotic}.
            \end{rem}

            \begin{proof}[Proof of Theorem~\ref{thm:Asymptotic}]

            Let $a_q$ as in Theorem~\ref{thm:CInftyQ}, so that
                \begin{eqnarray*}
                    C_{\infty,q}^q & = & \dfrac{1 - a_q^2}{2\pi} \int_0^{2\pi} |e^{it} - a_q|^{q-2} \, dt \\
                        & = & \dfrac{(1 - a_q)(1 + a_q)^{q-1}}{2\pi} \int_0^{2\pi} \left( 1 - \dfrac{4a_q}{(1 + a_q)^2} \sin^2 \dfrac{t}{2}\right)^\frac{q-2}{2} \, dt.
                \end{eqnarray*}
                This last integral, as a function of the quotient $\frac{4 a_q}{(1 + a_q)^2} \in (0,1)$, is decreasing. An application of mean value theorem gives
                    \begin{eqnarray*}
                        C_{\infty,q}^q & \leq & (1 - a_q) \left(1 + a_q \right)^{q-1} \left(  \dfrac{1}{2\pi} \int_0^{2\pi} \left( 1 - \sin^2 \dfrac{t}{2} \right)^\frac{q-2}{2} \, dt + \dfrac{q-2}{4} \left( 1 - \dfrac{4a_q}{(1 + a_q)^2}\right) \right) \\
                            & = & (1 - a_q) \left(1 + a_q \right)^{q-1} \left(  \dfrac{1}{2\pi} \int_0^{2\pi} \left( 1 - \sin^2 \dfrac{t}{2} \right)^\frac{q-2}{2} \, dt + \dfrac{q-2}{4} \left( \dfrac{1 - a_q}{1 + a_q}\right)^2 \right)
                    \end{eqnarray*}
                    
                First, note that $x \mapsto (1 - x)(1 + x)^{q-1}$ attains its maximum at $\frac{q-2}{q}$, so
                    \[
                        (1 - a_q)(1 + a_q)^{q-1} \leq \dfrac{2^q}{q-1} \left( 1 - \dfrac{1}{q}\right)^{q}.
                    \]
                    Also, observe that
                    \begin{eqnarray*}
                        \dfrac{1}{2\pi} \int_0^{2\pi} \left( 1 - \sin^2 \dfrac{t}{2} \right)^\frac{q-2}{2} \, dt & = & \dfrac{2}{\pi} \int_0^{\frac{\pi}{2}} \cos^{q-2} \theta \, d\theta \\
                            & = & \dfrac{\Gamma \left( \frac{q-1}{2}\right)}{ \sqrt{\pi} \Gamma \left( \frac{q}{2} \right)},
                    \end{eqnarray*}
                    where $\Gamma$ denotes the Euler Gamma function. Also, the function $x \mapsto \frac{1 - x}{1+x}$ is decreasing in $(-1,\infty)$. Hence, the bound $a_q \geq \sqrt{\frac{q-4}{q}}$ yields that
                    \[
                        \dfrac{1 - a_q}{1 + a_q} \leq \dfrac{2}{q - 2 + \sqrt{q(q-4)}}.
                    \]
                    Finally, applying the upper bound $a_q \leq \sqrt{\frac{q-2}{q+2}}$ we have that
                    \[
                        C_{\infty, q} \leq 2 \left(1 - \dfrac{1}{q} \right) \left( \dfrac{1}{q-1} \left( \dfrac{\Gamma \left(\frac{q-1}{2} \right)}{\sqrt{\pi} \Gamma \left( \frac{q}{2}\right)} + \dfrac{q-2}{(q-2 + \sqrt{q(q-4)})^2} \right)\right)^\frac{1}{q}.
                    \]

                On the other hand, comparing with $a = \frac{q-2}{q}$ we deduce that
                    \[
                        C_{\infty,q} \geq 2 \left(1 - \dfrac{1}{q} \right) \left( \dfrac{\Gamma \left(\frac{q-1}{2} \right)}{\sqrt{\pi} (q - 1) \Gamma \left( \frac{q}{2} \right)}\right)^\frac{1}{q}
                    \]
                    It remains to show that the function
                    \[
                        q \longmapsto \left(1 + \dfrac{\sqrt{\pi} (q-2) \Gamma \left( \frac{q}{2}\right)}{(q-2 + \sqrt{q(q-4)})^2 \Gamma \left( \frac{q-1}{2}\right)} \right)^\frac{1}{q},
                    \]
                    is decreasing in $(4, \infty)$. To this end, it suffices to check that
                    \[
                        g(q) = \log (q-2) - 2 \log \big (q - 2 + \sqrt{q(q-4)} \big) + \log \Gamma \left( \dfrac{q}{2}\right) - \log \Gamma \left( \dfrac{q-1}{2}\right)
                    \]
                    is decreasing as well. The logarithmic derivative of $\Gamma$, commonly known as the digamma function $\psi$, satisfies that
                    \begin{eqnarray*}
                        \psi \left( \dfrac{q}{2} \right) - \psi \left( \dfrac{q-1}{2} \right)  & = & \dfrac{1}{2} \sum_{n = 1}^\infty \dfrac{1}{\left( \frac{q}{2} + n - \frac{3}{2}\right) \left( \frac{q}{2} + n - 1\right)} \\
                            & < & \dfrac{1}{2} \int_{\frac{1}{2}}^\infty \dfrac{1}{\left( \frac{q}{2} + x - \frac{3}{2}\right) \left( \frac{q}{2} + x - 1\right)} \, dx \\
                            & = & \log \left( \dfrac{q-1}{q-2} \right)
                    \end{eqnarray*}
                    (see, for instance, \cite[Exercise~9.26]{MR2933135}). Thus, we will have that
                    \[
                        g'(p) < \dfrac{1}{q-2} - \dfrac{2}{\sqrt{q(q-4)}} + \dfrac{1}{2} \log \left( \dfrac{q-1}{q-2}\right) < 0, \quad 4 < q,
                    \]
                    because of the elementary inequalities $q(q-4) \leq (q - 2)^2$ and $\log \left( \frac{q-1}{q-2}\right) < \frac{1}{q-2}$.
            \end{proof}

            In the special case that $q$ is even, the function \eqref{eqn:Poisson} is a polynomial. Even in this case the explicit computation of $a_q$ is not trivial, so we can only determine the value $C_{\infty, q}$ when $q = 6$ and $q = 8$.
        
            \begin{coro} \label{coro:CInfty6}
                We have that $a_6 = \sqrt{\sqrt{2}-1}$ and
                    \[
                        C_{\infty, 6} = \sqrt[6]{4(\sqrt{2} - 1)}.
                    \]
            \end{coro}

        \begin{proof}
            In this case, we have that
                \[
                    G(a) = (1 - a^2) (1 + 4a^2 + a^4),
                \]
                so $G'(a) = -6a(a^4 + 2a^2-1)$. A direct computation shows that $\sqrt{\sqrt{2}-1} \in (0,1)$ is a zero, so
                \[
                    C_{\infty, 6}^6 = G\left(\sqrt{\sqrt{2}-1} \right) = 4 (\sqrt{2} - 1).
                \]
        \end{proof}
        
        \begin{coro} \label{coro:CInfty8}
            We have that
                \[
                    a_8 = 2 \sqrt{\cos \left(\frac{1}{3}\arccos \left( -\dfrac{7}{8}\right) \right) - \dfrac{1}{2}}
                \]
                and
                \[
                    C_{\infty, 8} = \sqrt[8]{12 a_8^4 + 6 a_8^2 - 3} = 1.188372\ldots
                \]
        \end{coro}

        \begin{proof}
            For $q = 8$, we have
                \begin{equation} \label{eqn:FunctionG8}
                    G(a) = (1 - a^2)(1 + 9a^2 + 9a^4 + a^6),
                \end{equation}
                so $G'(a) = -8a (a^6 + 6a^4 - 2)$. Writing $a_8^2 = 2( 2 \cos t - 1)$, then $G' (a_8) = 0$ if and only if
                \[
                    16 \cos (3t) + 14 = 0.
                \]
                The root $t = \frac{1}{3} \arccos\left( -\frac{7}{8}\right)$ gives the unique critical point in $(0,1)$.
            
            Similarly, the relation $a_8^6 = 2 - 6a_8^4$ yields that
                \[
                    G(a_8) = 12 a_8^4 + 6 a_8^2 - 3.
                \]
        \end{proof}

    \section{Auxiliary results when $p < \infty$} \label{sec:Auxiliary}
        
        Once the contractivity and the case $p = \infty$ have been established, we will focus on the case $\infty > p \geq q > \max \left \{ \frac{4}{p^\ast}, 0 \right\}$ from now on.

        \subsection{Least superharmonic majorants}

            Consider the function
                \[
                    V_\lambda (z) = |z - 1|^q - \lambda |z|^p, \quad z \in \C,
                \]
                for $\lambda > 0$. In particular, we will have that
                \begin{equation} \label{eqn:LaplacianV}
                    \Delta V_\lambda (z) = q^2|z-1|^{q-2} - \lambda p^2 |z|^{p-2}, \quad z \not \in \{0, 1\},
                \end{equation}
                and for all $z$ when $p$ and $q$ are greater than or equal to 2. In this case, the function $V_\lambda$ is not subharmonic and this elementary fact will make the analysis in this case technically much more delicate.

            \begin{lemma} \label{lem:SuperharmonicMajorant}
                Let $p > q > 0$ and $\lambda > 0$. Then $V_\lambda$ has a continuous least superharmonic majorant $U_\lambda$. Furthermore, $U_\lambda$ is harmonic on the set $\{ U_\lambda > V_\lambda \}$ and there exists $R > 0$ such that
                    \[
                        U_\lambda(z) = V_\lambda(z), \quad |z| > R.
                    \]
            \end{lemma}
        
            \begin{proof}
                Since $p > q$, we have that
                    \[
                        \lim_{|z| \to \infty} \left( V_\lambda(z) + \dfrac{\lambda}{2} |z|^p\right) = - \infty.
                    \]
                    Thus, we can find $A$ big enough such that $V_\lambda(z) \leq A - \frac{\lambda}{2} |z|^p$. Since $V_\lambda(z)$ has a superharmonic majorant, the existence of $U_\lambda$ follows by Theorem~2 in \cite{MR50075} (see also \cite[p.~251]{MR2214477}). The same result guarantees that $U_\lambda$ is continuous in $\C$ and harmonic in $\{ U_\lambda > V_\lambda \}$.

                It remains to show that $U_\lambda$ coincides with $V_\lambda$ outside a disk. To this end, given a point $\zeta$ sufficiently far from the origin we will find a global superharmonic majorant $W_\zeta$ with $W_\zeta (\zeta) = V_\lambda (\zeta)$.
                
                Let $r_0 > 2$ and $c > 0$ such that $\Delta V_\lambda (z) \leq -c|z|^{p-2}$ if $|z| \geq r_0$. Those values exist because
                    \[
                        \lim_{|z| \to \infty} \dfrac{|z-1|^{q-2}}{|z|^{p-2}} = 0.
                    \]
                    Define $M = A + \frac{\lambda}{2} r_0^{p} - \min_{|z|=r_0} \{ |z - 1|^{q}\}$. For $r > 2r_0$, define
                    \[
                        \varepsilon_r = \dfrac{c}{4} \min_{r_0 \leq s \leq 2r} \{ s^{p-2} \},
                    \]
                    so $\lim_{r \to \infty} r^2 \varepsilon_r = \infty$. Let $R > 2r_0$ such that $r^2 \varepsilon_r > 4 M$ if $r \geq R$.

                Let $\zeta$ with $|\zeta| \geq R$. For $|z| > r_0$, define
                    \[
                        \tilde{V}_\zeta (z) = \left \{ \begin{array}{ll}
                            V_\lambda (z) + \min \{ \varepsilon_{|\zeta|} |z - \zeta|^2, M\} & \mbox{if } r_0 < |z| < 2|\zeta|,  \\
                            V_\lambda (z) + M & \mbox{if } |z| \geq 2|\zeta|.
                        \end{array} \right.
                    \]
                    The function $V_\lambda + M$ is superharmonic in $\{ |z| > r_0 \}$, and
                    \[
                        \Delta ( V_\lambda + \varepsilon_{|\zeta|} |z - \zeta|^2) \leq -c |z|^{p-2} + 4 \varepsilon_{|\zeta|} \leq 0, \quad r_0 < |z| < 2|\zeta|.
                    \]
                    Near the circles $|z| = r_0$ and $|z| = 2 |\zeta|$, we have that $\tilde{V}_\zeta = V_\lambda + M$ by the definitions of $M$ and $\varepsilon_{|\zeta|}$, so $\tilde{V}_\zeta$ is superharmonic in $\{ |z| > r_0 \}$.

                Clearly,
                    \[
                        \liminf_{z \to \xi} \tilde{V}_\zeta (z) = V_\lambda(\xi) + M \geq A - \frac{\lambda}{2} r_0^{p}, \quad |\xi| = r_0.
                    \]
                    By the gluing theorem (see \cite[Theorem~2.4.5]{MR1334766} for the subharmonic version), the function
                    \[
                        W_\zeta (z) = \left \{ \begin{array}{ll}
                            \min \left \{ A - \frac{\lambda}{2}|z|^p, \tilde{V}_\zeta (z) \right \} & \mbox{if } |z| > r_0,  \\
                            A - \frac{\lambda}{2} |z|^p & \mbox{if } |z| \leq r_0, 
                        \end{array}\right.
                    \]
                    is a superharmonic majorant of $V_\lambda$. So $U_\lambda (\zeta) \leq W_\zeta (\zeta) = V_\lambda(\zeta)$. This concludes the proof.
            \end{proof}
        
            \begin{rem}
                If $p = q$, a minor modification of the proof works as long as $\lambda > 1$. Indeed, in this case we have that
                    \[
                        V_\lambda (z) \leq A - \dfrac{\lambda - 1}{2} |z|^p, \quad z \in \C,
                    \]
                    if $A$ is large enough (so the least superharmonic majorant exists). The choice of $r_0$ and $c$ is also possible because $\lim_{|z| \to \infty} \frac{|z-1|^{p-2}}{|z|^{p-2}} = 1 < \lambda$. Setting
                    \[
                        M = A + \dfrac{\lambda + 1}{2} r_0^p - \min_{|z| = r_0} \{ |z - 1|^p \} 
                    \]
                    accordingly the same conclusion holds.
                    
                In general, we will say that $\lambda$ is admissible if $\lambda > 0$ when $p > q$; and if $\lambda > 1$ when $p = q$.
            \end{rem}

            \begin{rem} \label{rem:ConjugationSymmetry}
                Since $V_\lambda$ is conjugate symmetric, we will have that $U_\lambda(\overline{z})$ is also a superharmonic majorant and thus
                    \[
                        U_\lambda (z) = U_\lambda (\overline{z}), \quad \forall z \in \C.
                    \]
            \end{rem}

            We will devote the rest of the section to comparing $\C \setminus \supp \Delta U_\lambda$ (i.e., the largest open set where $U_\lambda$ is harmonic) with the discrepancy set $\{ U_\lambda > V_\lambda \}$. To this end, we will split the set of exponents $\left \{ p \geq q > \max \left \{ 0, \frac{4}{p^\ast}\right\}, p \neq 2 \right\}$ in two pieces.

            Observe that, if $p \geq q > \max \left \{ 0, \frac{4}{p^\ast}\right\}$, then $\sgn(p-2) = \sgn(q-2)$. Otherwise, we would have that $p > 2 \geq q$ and thus $\frac{4}{p^\ast} > q$, which is out of consideration in this section. Then, define
                \begin{equation} \label{eqn:Exponents+}
                    \mathcal{E}_{+} = \left \{ 2 < q < 4, q \leq p < \frac{4}{4-q} \right\} \bigcup \{ 4 \leq q \leq p \}
                \end{equation}
                and
                \begin{equation} \label{eqn:Exponents-}
                    \mathcal{E}_{-} = \left \{ q < 2, q \leq p < \frac{4}{4-q} \right\},
                \end{equation}
                so that the sign of $q - 2$ is positive in $\mathcal{E}_{+}$ and negative in $\mathcal{E}_{-}$.

            We will first show that $\{ U_\lambda > V_\lambda \}$ is always connected.
            
            \begin{lemma} \label{lem:ConnectedDiscrepancy}
                We have that $\{ \Delta V_\lambda > 0 \} \subset \{ U_\lambda > V_\lambda \}$. Both sets are connected.
            \end{lemma}

            \begin{proof}
                If $(p,q) \in \mathcal{E}_+$, then $\Delta V_\lambda$ is continuous in $\C$. When $(p,q) \in \mathcal{E}_-$, we may regard $\Delta V_\lambda$ as a continuous function to the extended real line, and hence both sets are open. Furthermore, they are bounded because $U_\lambda = V_\lambda$ outside $R \overline{\D}$.

                By contradiction, suppose that there exists $z_0$ with $\Delta V_\lambda (z_0) > 0$ and $U_\lambda(z_0) = V_\lambda(z_0)$. Then, there exists a ball centered at $z_0$ where $U_\lambda -V_\lambda \geq 0$ is superharmonic but this is possible only when $U_\lambda \equiv V_\lambda$ in such ball by the minimum principle. This contradicts the fact that $\Delta V_\lambda > 0$ there. Summing up, we have that $\{ \Delta V_\lambda > 0 \} \subset \{U_\lambda > V_\lambda \}$. Actually, a similar argument shows that every connected component of $\{ U_\lambda > V_\lambda \}$ has non-empty intersection with $\{ \Delta V_\lambda > 0\}$.

                If $z \not \in \{0, 1\}$, then $\Delta V_\lambda(z) > 0$ if and only if $k(z) > \log \frac{\lambda p^2}{q^2}$, where
                    \[
                        k(z) = (q - 2) \log |z-1| - (p - 2) \log |z|.
                    \]
                    This function is harmonic in $\C \setminus \{0, 1\}$.
                    If $D$ is a connected component of $\{ \Delta V_\lambda > 0\}$ with $D \cap \{0,1\} = \emptyset$, then $k$ would be harmonic with $k > \log \frac{\lambda p^2}{q^2}$ in $D$ and $k \equiv \log \frac{\lambda p^2}{q^2}$ in $\partial D$, which is impossible. Thus $D \cap \{ 0, 1\} \neq \emptyset$, and only one of those points belongs to $\{ \Delta V_\lambda > 0\}$. Hence, $\{ \Delta V_\lambda > 0 \}$ is connected and so is $\{ U_\lambda > V_\lambda \}$.
            \end{proof}

            \begin{rem} \label{rem:01Discrepancy}
                Observe that $0 \in \{ U_\lambda > V_\lambda \}$ when $(p,q) \in \mathcal{E}_+$; while $1 \in \{ U_\lambda > V_\lambda \}$ if $(p,q) \in \mathcal{E}_-$.
            \end{rem}

            The following step is to determine the angular behavior of $U_\lambda - V_\lambda$. Namely, we will show that the function
                \begin{equation} \label{eqn:DiscrepancyOverCircles}
                    U_\lambda(a + re^{it}) - V_\lambda (a + re^{it}), \quad 0 \leq t \leq \pi,
                \end{equation}
                is monotonic when $0 \leq a \leq 1$ and $r > 0$. To this end, we will need the following geometric lemmata.
            
            \begin{lemma} \label{lem:Reflection}
                Let $\rho$ be a real-valued locally integrable function in $\C$, and let $u$ be a continuous, non-negative and compactly supported function with
                    \[
                        \Delta u \leq -\rho \quad \mbox{ and } \quad \Delta u = -\rho \mbox{ on } \{ u > 0 \},
                    \]
                    in the sense of distributions. Consider a line $L$, an open half-plane $H$ with $\partial H = L$, and $S$ the reflection with respect to $L$. If $\rho - \rho \circ S \geq 0$ almost everywhere on $H$, then $u - u \circ S \geq 0$ on $H$.
            \end{lemma}

            \begin{proof}
                By contradiction, suppose that $\{ z \in H \, : \, u \big (S(z) \big) > u(z) \}$ is non-empty. Since the Laplace operator commutes with isometries, we will have that
                    \[
                        \Delta (u \circ S) = - \rho \circ S \quad \mbox{on } \{ z \in H \, : \, u \big (S(z) \big) > u(z) \}.
                    \]
                    Thus, in the distributional sense we will have that
                    \[
                        \Delta ( u \circ S - u) \geq \rho - \rho \circ S\geq 0
                    \]
                    on the same set. Therefore, the continuous function $u \circ S - u$ is subharmonic there, and maximum principle would yield that $u \circ S = u$ (recall that $S$ fixes the line $L$). This is impossible, so the set $\{ z \in H \, : \, u \big (S(z) \big) > u(z) \}$ must be empty.
            \end{proof}

            \begin{rem}
                Note that the same proof yields that $u - u \circ S \leq 0$ on $H$ as long as $\rho - \rho \circ S \leq 0$ almost everywhere on $H$.
            \end{rem}

            \begin{lemma} \label{lem:ReflectionSign}
                Let $L$ be a non-horizontal line containing the point $a \in \R$, and let $H$ be the open half-plane with $\partial H = L$ and $(-\infty, a) \subset H$. If $S$ is the reflection with respect to $L$, then
                    \[
                        \sgn \big( |S(z) - w| - |z - w|\big) = \sgn (a - w)
                    \]
                    if $z \in H$ and $w \in \R$.
            \end{lemma}

            \begin{proof}
                Let $n$ be the unit vector, orthogonal to $L$ and pointing into $H$. If we understand $n$ as an element of $\C$, we will have that $\Re n < 0$ and
                    \[
                        S(z) = z - 2 \Re \{ (z-a)\overline{n} \} n, \quad z \in \C.
                    \]
                    Note that $\Re \{ (z-a)\overline{n} \} > 0$ if and only if $z \in H$.
                    Therefore, we can check that
                    \[
                        |S(z) - w|^2 - |z - w|^2 = 4 \Re \{(z - a) \overline{n} \} \Re \{(w - a) \overline{n} \}, \quad z, w \in \C.
                    \]
                    In the case that $w \in \R$, we will have that $\sgn \Re \{ (w - a) \overline{n} \} = \sgn \{ a - w\}$. This concludes the proof.
            \end{proof}

            We are now able to establish the monotonicity of \eqref{eqn:DiscrepancyOverCircles}.
            
            \begin{lemma} \label{lem:AngularMonotonicity}
                Assume that $(p,q) \in \mathcal{E}_+$ and $\lambda$ admissible. If $0 \leq a \leq 1$ and $r > 0$, then
                    \begin{equation} \label{eqn:AngularMonotonicity}
                        (U_\lambda - V_\lambda) (a + re^{it_1}) \leq (U_\lambda - V_\lambda) (a + r e^{it_2}), \quad 0 \leq t_1 < t_2 \leq \pi.
                    \end{equation}
                    If $(p,q) \in \mathcal{E}_{-}$, then the converse inequality holds.
            \end{lemma}

            \begin{proof}
                Assume $(p,q) \in \mathcal{E}_+$ (the case $(p,q) \in \mathcal{E}_-$ is analogous). Let $L$ be the perpendicular bisector of the segment joining $z_1 = a + re^{it_1}$ and $z_2 = a + r e^{it_2}$ and $S$ its reflection. It is clear that $a \in L$ and $S(z_2) = z_1$. Let $H$ be the corresponding half-plane containing $(-\infty,a)$. Then $z_2 \in H$.

                Note that $\Delta V_\lambda (z) - \Delta V_\lambda\big( S(z) \big) \geq 0$ if $z \in H$. Indeed, since $0 \leq a \leq 1$ and $(p,q) \in \mathcal{E}_+$, by Lemma~\ref{lem:ReflectionSign}, we will have that
                    \[
                        |z-1|^{q-2} \geq |S(z) - 1|^{q-2} \quad \mbox{ and } \quad |S(z)|^{p-2} \geq |z|^{p-2}
                    \]
                    when $z \in H$, so the claim follows by \eqref{eqn:LaplacianV}. Applying Lemma~\ref{lem:Reflection} to $\rho = \Delta V_\lambda$ and $u = U_\lambda - V_\lambda$ we get \eqref{eqn:AngularMonotonicity}.
            \end{proof}
                
            \begin{lemma} \label{lem:SuperharmonicDerivative}
                Let $p \geq q > \max \left \{0, \frac{4}{p^\ast} \right\}$ and $\lambda$ admissible. Let $\Omega \subset \{ \Im z > 0 \}$ be an open set where $U_\lambda$ is harmonic, and $0 \leq a \leq 1$. Using the notation $z = a + re^{it}$, define
                    \begin{equation} \label{eqn:AngleDerivative}
                        v_a (z) = \sgn(q-2) \dfrac{\partial (U_\lambda - V_\lambda)}{\partial t} (z), \quad z \in \Omega.
                    \end{equation}
                    Then $v_a$ is a non-negative function with
                    \[
                        \Delta v_a (z) = - \Im z \big ((1 - a) q^2 |q-2|  |z - 1|^{q-4} + \lambda a p^2 |p-2||z|^{p-4}\big) < 0.
                    \]
            \end{lemma}

            \begin{proof}
                Since $U_\lambda$ is harmonic in $\Omega$, $U_\lambda - V_\lambda$ is smooth in $\Omega$ and then $v_a (z) \geq 0$ by Lemma~\ref{lem:AngularMonotonicity}. The regularity of $U_\lambda - V_\lambda$ also yields that
                    \begin{eqnarray*}
                        \Delta v_a(z) & = &\sgn (q - 2) \dfrac{\partial}{\partial t} \big( \Delta (U_\lambda-V_\lambda) \big) (z) \\
                            & = & - \sgn (q - 2) \dfrac{\partial}{\partial t} \Delta V_\lambda (z) \\
                            & = & -\Im z \big ((1 - a) q^2 |q-2|  |z - 1|^{q-4} + \lambda a p^2 |p-2||z|^{p-4}\big)
                    \end{eqnarray*}
            \end{proof}

            \begin{lemma} \label{lem:Countability}
                Let $p \geq q > \max \left\{0, \frac{4}{p^\ast}\right\}$ and $\lambda$ admissible. Assume that $U_\lambda(1) > V_\lambda(1)$, and let $G$ be the connected component of $\C \setminus \supp \Delta U_\lambda$ containing 1. Define
                    \[
                        \mathcal{C} = G \cap \{ U_\lambda = V_\lambda \}.
                    \]
                    Then $\mathcal{C}$ is countable and
                    \[
                        \mathcal{C} \subset \left \{ \begin{array}{cc}
                            (1,\infty) & \mbox{if } (p,q) \in \mathcal{E}_+, \\
                            (-\infty, 0] & \mbox{if } (p,q) \in \mathcal{E}_-. 
                        \end{array} \right.
                    \]
            \end{lemma}

            \begin{proof}
                We will check first that $\mathcal{C} \subset \R$. Suppose that there exists $z_0 \in \mathcal{C}$ with $\Im z_0 \neq 0$. Without loss of generality, assume that $\Im z_0 >0$ by Remark~\ref{rem:ConjugationSymmetry}. Since $U_\lambda - V_\lambda$ attains its minimum at $z_0$, we will have that $\nabla (U_\lambda - V_\lambda) (z_0) = 0$. In particular, the non-negative function $v_a$ introduced in \eqref{eqn:AngleDerivative} vanishes at $z_0$. However, this contradicts the superharmonicity of $v_a$ in a ball around $z_0$. Consequently, $\mathcal{C} \subset \R$.

                Now, write $z = x + iy$. If $x_0 \in \mathcal{C} \setminus \{0,1\}$, let $D$ be an open disk centered at $x_0$ such that $U_\lambda$ is harmonic in $D$ and $0,1 \not \in D$. If $D^+ = D \cap \{ y > 0 \}$, Lemma~\ref{lem:SuperharmonicDerivative} yields that $v_a > 0$ in $D^+$ for all $a \in [0,1]$. The conjugate symmetry of $U_\lambda$ and $V_\lambda$ implies that
                    \[
                        \dfrac{\partial (U_\lambda-V_\lambda)}{\partial y} (x,0) = 0,
                    \]
                    on the diameter of $D^+$. Consequently, the chain rule yields that $v_a = 0$ there. Then $\frac{\partial (U_\lambda-V_\lambda)}{\partial x} (x_0,0) = 0$ and Hopf's lemma \cite[p.~327]{MR2597943} imply that
                    \[
                        0 < \dfrac{\partial v_a}{\partial y} (x_0,0) = \sgn(q-2) (x_0 - a) \dfrac{\partial^2 (U_\lambda-V_\lambda)}{\partial y^2} (x_0,0).
                    \]
                    The latter derivative is non-negative because $x_0$ minimizes $U_\lambda - V_\lambda$. Summing up, we have that
                    \[
                        \sgn(q - 2) = \sgn (x_0 - a).
                    \]
                
                If $(p,q) \in \mathcal{E}_+$, choosing $a = 1$ implies that $x_0 > 1$. The points $0,1 \not \in \mathcal{C}$ by hypothesis and Remark~\ref{rem:01Discrepancy}, so $\mathcal{C} \subset (1,\infty)$. When $(p,q) \in \mathcal{E}_-$, we have that $x_0 < 0$ by picking $a = 0$. Therefore $\mathcal{C} \subset (-\infty, 0]$.

                Now, we will show that $\mathcal{C}$ is countable. To this end, let $\mathcal{I}$ be a component interval of $(G \cap \R) \setminus \{0, 1\}$. Observe that the function $(U_\lambda - V_\lambda)(x)$ is real-analytic in $\mathcal{I}$, and thus $\mathcal{C} \cap \mathcal{I}$ has no accumulation points or $\mathcal{I} \subset \mathcal{C}$. Let us check that this is not possible.
                
                First, consider the case $(p,q) \in \mathcal{E}_+$. On the contrary, suppose that there is $\mathcal{I} \subset \mathcal{C} \subset (1,\infty)$. $U_\lambda - V_\lambda$ is minimized in $\mathcal{I}$, so we will have that
                    \[
                        \dfrac{\partial U_\lambda}{\partial x} (x,0) = \dfrac{\partial V_\lambda}{\partial x} (x,0) \quad \mbox{ and } \quad \dfrac{\partial U_\lambda}{\partial y} (x,0) = \dfrac{\partial V_\lambda}{\partial y} (x,0) = 0,
                    \]
                    for all $x \in \mathcal{I}$. On the one hand,
                    \[
                        \dfrac{\partial V_\lambda}{\partial x} (x, 0) = q (x - 1)^{q-1} - \lambda p x^{p-1}, \quad x \in \mathcal{I}.
                    \]
                    On the other hand, harmonicity of $U_\lambda$ implies that
                    \[
                        g(z) = 2\dfrac{\partial U_\lambda}{\partial z} (z) = \dfrac{\partial U_\lambda}{\partial x} (z) - i \dfrac{\partial U_\lambda}{\partial y} (z), \quad z \in G,
                    \]
                    is holomorphic.
                    
                If $\tilde{G}$ is the connected component of $G \setminus (-\infty,1]$ containing $\mathcal{I}$, then identity principle implies that
                    \begin{equation} \label{eqn:IdentityPrinciple}
                        g(z) = q (z - 1)^{q-1} - \lambda p z^{p-1}, \quad z \in \tilde{G},
                    \end{equation}
                    where we are considering the principal branch $z^p = e^{p \Log z}$. We will find the contradiction by considering the three following cases:

                    \begin{enumerate}
                        \item Suppose that $q \not \in \Z$, and introduce
                            \[
                                k(z) = \dfrac{z g'(z) - (p-1)g(z)}{(q-p)z + p - 1}, \quad z \in G \setminus \left\{ \dfrac{p-1}{p-q} \right\}
                            \]
                            (if $p = q$, nothing is removed). By \eqref{eqn:IdentityPrinciple}, we have that
                            \begin{equation} \label{eqn:Contradiction1}
                                k(z) = q (z - 1)^{q - 2}, \quad z \in \tilde{G}.
                            \end{equation}
                            Hence, $(z - 1) k'(z) - (q-2) k(z)$ is holomorphic in $G \setminus \left\{ \frac{p-1}{p-q} \right\}$ and vanishing in the open set $\tilde{G}$. Since $1 \in G \setminus \left\{ \frac{p-1}{p-q} \right\}$, expanding $k (z) = \sum_{n \geq 0} k_n (z-1)^n$ on a disk centered at 1 implies that
                            \[
                                (n - q + 2) k_n = 0, \quad \forall n \geq 0.
                            \]
                            But this means that $k \equiv 0$, which contradicts \eqref{eqn:Contradiction1}.

                        \item When $q \in \Z$ but $p \not \in \Z$, recall that $0 \in G$ by Remark~\ref{rem:01Discrepancy}. Thus we can work instead with
                            \[
                                k(z) = \dfrac{(z - 1) g'(z) - (q-1) g(z)}{(q-p) z + p - 1}, \quad z \in G \setminus \left\{ \dfrac{p-1}{p-q}\right\}.
                            \]
                            By \eqref{eqn:IdentityPrinciple}, $k(z) = \lambda pz^{p-2}$ on $\tilde{G}$. Hence $z k'(z) - (p - 2) k(z)$ is holomorphic in $G \setminus \left \{\frac{p-1}{p-q} \right\}$ and vanishes on the open set $\tilde{G}$, so it vanishes on all of $G \setminus \left\{\frac{p-1}{p-q} \right\}$. Since $0 \in \{U_\lambda > V_\lambda \} \subset G$ by Lemma~\ref{lem:ConnectedDiscrepancy} and Remark~\ref{rem:01Discrepancy}, expanding $k(z) = \sum_{n \geq 0} k_n z^n$ on a disk centered at $0$ gives $(n-p+2) k_n = 0$ for all $n \geq 0$. As $p \not \in \Z$, $k \equiv 0$, which contradicts $k(z) = \lambda pz^{p-2}$ on $\tilde{G}$.

                        \item Finally, suppose that both exponents are integers. Then,
                            \begin{equation} \label{eqn:Contradiction2}
                                U_\lambda(z) = V_\lambda(z) = \Re \{ (z-1)^q - \lambda z^p \}, \quad \forall z \in \mathcal{I}.
                            \end{equation}
                            Since $g(z) = q (z -1)^{q-1} - \lambda p z^{p-1}$ on $\mathcal{I}$, we have that \eqref{eqn:Contradiction2} extends to the whole $G$. In particular, $U_\lambda(1) = V_\lambda(1)$ which contradicts the hypothesis.
                    \end{enumerate}

                When $(p,q) \in \mathcal{E}_-$, every component interval $\mathcal{I}$ of $(G \cap \R) \setminus \{0,1\}$ with $\mathcal{I} \subset \mathcal{C}$ must lie on $(-\infty, 0)$. Let $\tilde{G}$ be the connected component of $G \setminus [0, \infty)$ containing $\mathcal{I}$. Similarly to the positive case, identity principle yields that the function $g(z) = 2 \frac{\partial U_\lambda}{\partial z} (z)$ satisfies that
                    \begin{equation} \label{eqn:Contradiction3}
                        g(z) = \lambda p (-z)^{p-1} - q (1 - z)^{q-1}, \quad z \in \tilde{G}.
                    \end{equation}
                    Again, we split the proof in three cases:
                    \begin{enumerate}
                        \item If $q \not \in \Z$, we can reproduce the positive case proof to reach a contradiction.

                        \item If $q \in \Z$, then $q = 1$ by the definition of $\mathcal{E}_-$. If $p \in \Z$, then $p = 1$ too, and recall that $\lambda > 1$ in this case. Thus,
                            \[
                                (U_\lambda - V_\lambda) (z) = 1 + (\lambda - 1)\Re \{z\} + \lambda |z| - | z - 1| \geq (\lambda - 1) (|z| + \Re{z}),
                            \]
                            when $z \in G$. Since $\partial G \subset \{ U_\lambda = V_\lambda \}$, then $\partial G \subset (-\infty, 0]$. However, $G$ is a bounded set containing $1$, so $\partial G \cap [1,\infty) \neq \emptyset$ which is impossible.

                        \item Finally, assume $q = 1 < p < \frac{4}{3}$. Then, we will have that $g'(z) = -\lambda p(p-1) (-z)^{p-2}$. Unlike the positive case, we cannot use that $0 \in G$. We will need to use again Lemma~\ref{lem:AngularMonotonicity}.

                        Fix $x_0 \in \mathcal{I}$ and $0 < \delta < \frac{|x_0|}{2}$ with $\overline{\{ |z - x_0| < 2\delta\}} \subset G$ and $\{ |z  -x_0| < 2\delta \} \cap \R \subset \mathcal{I}$. Then $\{ |z - x_0| < 2\delta \} \subset G \setminus [0, \infty)$ and hence $\{ |z - x_0| < 2\delta \} \subset \tilde{G}$.
                        
                        Since $x_0 + \delta i \not \in \mathcal{C}$ (it has non-zero imaginary part), $U_\lambda(x_0 + \delta i) > V_\lambda(x_0 + \delta i)$. Write $x_0 + \delta i= r_0 e^{i t_0}$ for $r_0 > 0$ and $t_0 \in \left( \frac{\pi}{2}, \pi \right)$. Then, Lemma~\ref{lem:AngularMonotonicity} implies that
                            \[
                                (U_\lambda - V_\lambda) (r_0 e^{it}) > 0, \quad 0 \leq t \leq t_0.
                            \]
                            In other words, the arc $\{ r_0 e^{it} : 0 < t \leq t_0 \}$ lies in $G \setminus [0, \infty)$ and $r_0e^{it_0} \in \tilde{G}$, so all the arc belongs to the same component and $r_0 \in G$. Similarly, we have that $\{ r_0e^{-it} : 0 < t \leq t_0\} \subset \tilde{G}$. Applying \eqref{eqn:Contradiction3} we have that
                            \[
                                \sin \big( (p-2) \pi \big) = 0,
                            \]
                            but that is not possible because $p \not \in \Z$. This completes the proof.
                    \end{enumerate}
            \end{proof}

        \subsection{Universal covering maps}

            Let $D$ be a bounded domain of $\C$. Later we will choose $D$ to be either $\{ U_\lambda > V_\lambda \}$ or a connected component of $\C \setminus \supp \Delta U_\lambda$, but the facts described in this section hold for general domains.
                
            In the case that $D$ is simply connected, we may apply Riemann mapping theorem \cite[Section~1.5]{MR708494} to find a univalent function $\Phi : \D \to D$, which will be unique once we fix $\Phi(0)$ and the sign of $\Phi'(0)$. When $D$ is not simply connected, we will overcome this difficulty by considering the notion of \emph{(universal) covering maps}. For the sake of completeness, the rest of the subsection will be devoted to collecting the necessary facts of these objects.

            Given a topological space $X$, recall that a covering map of $D$ is a continuous function $\Phi : X \to D$ such that for every $\zeta \in D$ there is an open neighborhood $\mathcal{U}$ and a family of disjoint open sets $\{ \mathcal{V}_j \}_{j \in J}$ such that
                \begin{equation} \label{eqn:CoveringMap}
                    \Phi^{-1} (\mathcal{U}) = \bigcup_{j \in J} \mathcal{V}_j
                \end{equation}
                and the restriction $\Phi|_{\mathcal{V}_j} : \mathcal{V}_j \to \mathcal{U}$ is a homeomorphism for every $j$.
                    
            Fix $\zeta_0 \in D$, and consider that two continuous paths starting at $\zeta_0$ are equivalent if they have the same endpoint and one can be continuously deformed into the other while keeping the endpoints fixed. The \emph{universal cover} of $D$, $\tilde{D}$, is defined as the quotient set of this equivalence relation. Since $D$ is path-connected and locally simply connected, we can endow $\tilde{D}$ with a topology that makes it simply connected and the correspondence that assigns each path its endpoint is a surjective covering map of $D$ \cite[Theorem~5.3]{MR1185074}. Furthermore, this correspondence will be holomorphic (in the context of Riemann surfaces \cite[Definition~1.9]{MR1185074}).

            As an application of the uniformization theorem \cite[Theorem~IV.4.1]{MR1139765}, $\tilde{D}$ is conformally equivalent to the unit disk $\D$ because $D$ is bounded. Using this identification, we construct the universal covering map $\Phi : \D \to D$ which will be holomorphic in the classical sense. Pre-composing with a disk automorphism allows us to fix the value of $\Phi(0)$ as we wish. If we also impose $\Phi'(0) > 0$ the mapping will be unique.
            
            By the lifting theorem for coverings \cite[Theorem~4.17]{MR1185074}, if the image of $f \in H^\infty$ lies in $D$, then there exists an analytic self-map $\omega$ of $\D$ such that
                \[
                    f = \Phi \circ \omega.
                \]
                In the case that $\omega$ is an automorphism with $\Phi = \Phi \circ \omega$, we say that $\omega$ is a deck transformation of $D$. The domain $D$ is simply connected if and only if the identity is its unique deck transformation \cite[Theorem~5.6]{MR1185074}.

            As a bounded analytic function, the aforementioned Fatou's theorem guarantees the existence of radial limits of $\Phi$ almost everywhere. Property \eqref{eqn:CoveringMap} implies that none of these limits can belong to $D$. An explanation of this fact will appear later during the proof of Lemma~\ref{lem:GammaExtremals}. For further information regarding the boundary behavior of universal covering maps (and an introduction to these mappings), see \cite{MR4885581}.

            In the special case that $0 \in D$, the following facts can be deduced about the canonical factorization of $\Phi$:

            \begin{lemma} \label{lem:ZeroesFactorizationPhi}
                Let $D$ be a bounded domain containing the origin, and let $\Phi$ be a universal covering map with $\Phi'(0) > 0$. Then:
                    \begin{enumerate}
                        \item \label{lem:ZeroesPhi} The zeroes of $\Phi$ are simple. Furthermore, it has exactly one zero if and only if $D$ is simply connected.

                        \item \label{lem:FactorizationPhi} The function $\Phi$ has no singular inner factor, and its outer factor has its inverse in $H^\infty$.
                    \end{enumerate}
            \end{lemma}

            \begin{proof}
                The set $\Phi^{-1} (0)$ is non-empty because $\Phi$ is surjective. All of the zeroes are simple because the universal covering map is locally injective.

                If $D$ is simply connected, then $\Phi$ is its Riemann mapping and has exactly one zero. Conversely, if $a \in \D$ is the unique zero and $\omega$ is a deck transformation, then
                    \[
                        \omega (a) = a \quad \mbox{ and } \quad \omega' (a) > 0,
                    \]
                    so $\omega (z) = z$ for all $z$. Then, $D$ is simply connected. This completes the proof of part \eqref{lem:ZeroesPhi}.

                    A non-trivial singular inner factor would mean that there exists $e^{it}$ in its support such that $\lim_{r \to 1^-} \Phi(re^{it}) = 0$ (for instance, see Theorem~II.6.2 of \cite{MR2261424}), which is not possible because 0 is an interior point. Observe further that
                    \[
                        0 < \min_{z \in \partial D} \{ |z| \} \leq |\Phi(e^{it})| \leq \| \Phi \|_\infty, \quad \mbox{almost everywhere}.
                    \]
                    This immediately shows that the outer factor of $\Phi$ is invertible in $H^\infty$. 
            \end{proof}

        \subsection{The structural result}
        
            Given the constructed function $U = U_{\lambda}$, we define
                \begin{equation} \label{eqn:GammaDefinition}
                    \Gamma_{p,q} (\lambda) = U_{\lambda} (1).
                \end{equation}
        
            \begin{prop} \label{prop:Gamma}
                Let $p \geq q > \max \left \{\frac{4}{p^\ast}, 0 \right\}$ and $\lambda$ admissible. We have that
                    \begin{equation} \label{eqn:Gamma}
                        \Gamma_{p,q} (\lambda) = \max_{f \in H^p, f(0) =1} \left \{ \| f - 1 \|_q^q - \lambda \| f \|_p^p \right \}.
                    \end{equation}
                    Moreover, there is a bounded maximizer of \eqref{eqn:Gamma}.
            \end{prop}
        
            \begin{proof}
                Let $f \in H^p$ with $f(0) = 1$. Since $f$ is analytic, $U_\lambda \circ f$ is superharmonic in $\D$ and thus
                    \[
                        \| f_r - 1 \|_q^q - \lambda \| f_r \|_p^p \leq \dfrac{1}{2\pi} \int_0^{2\pi} U_\lambda \big( f(re^{it}) \big) \, dt \leq U_\lambda (1) = \Gamma_{p,q} (\lambda),
                    \]
                    so convergence to boundary values shows that
                    \[
                        \sup_{f \in H^p, f(0) =1} \left \{ \| f - 1 \|_q^q - \lambda \| f \|_p^p \right \} \leq \Gamma_{p,q} (\lambda).
                    \]
        
                We will show now that the maximum is attained.
        
                If $U_\lambda (1) = V_\lambda (1)$, then $f \equiv 1$ attains the maximum.

                When $U_\lambda (1) > V_\lambda (1)$, since $U_\lambda$ is harmonic on $\{ U_\lambda > V_\lambda \}$, it suffices to find an analytic function $f : \D \to \{ U_\lambda > V_\lambda \}$ with $f(0) = 1$ and $f(e^{it}) \in \partial \{ U_\lambda > V_\lambda\}$ almost everywhere. The proof concludes by taking $f = \Psi_\lambda$, the universal covering map of $\{ U_\lambda > V_\lambda \}$ with $\Psi_\lambda(0) = 1$ and $\Psi_\lambda'(0) > 0$.
            \end{proof}

            \begin{rem} \label{rem:GammaBehavior}
                Observe that formula \eqref{eqn:Gamma} yields that $\Gamma_{p,q} (\lambda)$ is a convex (and hence continuous) and strictly decreasing function of $\lambda$. Actually, if $\lambda_1 < \lambda_2$ and $f$ is extremal for $\lambda_2$, we will have that
                    \[
                        \Gamma_{p,q} (\lambda_2) \leq \Gamma_{p,q} (\lambda_1) - (\lambda_2 - \lambda_1) \| f \|_p^p \leq \Gamma_{p,q} (\lambda_1) - (\lambda_2 - \lambda_1).
                    \]
                    In particular, we will have that $\lim_{\lambda \to \infty} \Gamma_{p,q} (\lambda) = - \infty$. 
            \end{rem}

            \begin{lemma} \label{lem:GammaExtremals}
                Let $p \geq q > \max \left\{ \frac{4}{p^\ast}, 0\right\}$ and $\lambda$ admissible. Suppose that $1 \in \{ U_\lambda > V_\lambda \}$ (that is, that $\Gamma_{p,q}(\lambda) > - \lambda$). Let $G$ be the connected component of $\C \setminus \supp \Delta U_\lambda$ containing it. Consider $\Phi_\lambda : \D \to G$ the universal covering map of $G$ with $\Phi_\lambda (0) = 1$ and $\Phi_\lambda'(0) > 0$. Then $f$ is a maximizer of \eqref{eqn:Gamma} if and only if
                    \[
                        f = \Phi_\lambda \circ I,
                    \]
                    where $I$ is an inner function with $I(0) = 0$.
            \end{lemma}
        
            \begin{proof}
                If $f$ is a maximizer of \eqref{eqn:Gamma}, in particular we have that
                    \[
                        \| f - 1 \|_q^q - \lambda \|f\|_p^p = \dfrac{1}{2\pi} \int_{0}^{2\pi} U_\lambda \big( f(re^{it}) \big) \, dt = U_\lambda \big( f(0) \big), 
                    \]
                    for all $0 < r < 1$. This means that $U_\lambda \circ f = V_\lambda \circ f$ almost everywhere on $\T$, and that $U_\lambda \circ f$ is harmonic. Thus $f(\D) \subset \C \setminus \supp \Delta U_\lambda$. Actually, $f(\D) \subset G$ because it is connected and $1 \in f(\D)$. Consequently, there exists $\omega : \D \to \D$ with $\omega (0) = 0$ such that
                    \[
                        f(z) = \Phi_\lambda \big( \omega(z) \big), \quad \forall z \in \D.
                    \]

                It remains to show that $\omega$ is inner. If not, there exists $E \subset \T$ of positive measure such that $|\omega| < 1$ almost everywhere on $E$. Then $f(E) \subset G \cap \{ U_\lambda = V_\lambda \}$, but this set is countable by Lemma~\ref{lem:Countability}. Hence, the boundary values of $f$ are constant on a set of positive measure but this is possible only when it is constant \cite[Theorem~2.2]{MR268655}. However $f \not \equiv 1$ because that would mean that
                    \[
                        U_\lambda(1) = -\lambda = V_\lambda(1),
                    \]
                    contradicting the hypothesis. Then, $\omega$ must be inner.

                Conversely, let $f=\Phi_\lambda\circ I$ with $I$ inner and $I(0)=0$. Then $f$ is bounded, $f(0)=1$, and $U_\lambda\circ f$ is bounded and harmonic. Hence the mean of $U_\lambda(f)$ over $\T$ equals $U_\lambda(1)$. For almost every $e^{it} \in\T$, $|I(e^{it})|=1$ and the radial limit $f(e^{it})$ exists.

                Suppose that $f(e^{it}) = w \in G$. Take an evenly covered neighborhood $\mathcal{U}$ of $w$. For $r$ close to $1$, $f(re^{it})\in \mathcal{U}$, so the lift $I(re^{it})$ of the path $f(re^{it})$ stays in one sheet $\mathcal{V}_j$. Then $I(re^{it}) \to (\Phi_\lambda|_{\mathcal V_j})^{-1}(e^{it})\in\D$, which contradicts $|I(e^{it})|=1$.

                Hence $f (e^{it})\in\partial G \subset \supp \Delta U_\lambda \subset \{U_\lambda = V_\lambda \}$ almost everywhere. The mean of $V_\lambda(f)$ therefore equals $U_\lambda(1) = \Gamma_{p,q}(\lambda)$, and $f$ is a maximizer.
            \end{proof}

        \section{The case $p \geq q > \max \left\{ \frac{4}{p^\ast}, 0 \right \}$} \label{sec:PNeqInfty}

            \subsection{Existence and structure of extremals}

                We now turn to the non-contractive range. To this end, we will need the function $\Gamma_{p,q}$ introduced in \eqref{eqn:GammaDefinition}. Depending on whether $p > q$ or $p = q$ the approach will differ. We will start assuming that $p > q$.
    
                \begin{prop} \label{prop:GammaToB}
                    Given $p > q > \frac{4}{p^\ast}$, write
                        \begin{equation} \label{eqn:Mpq}
                            M_{p,q} = \sup_{\lambda > 0} \left \{ \lambda^{\frac{q}{p-q}} \Gamma_{p,q} (\lambda) \right\}.
                        \end{equation}
                        Then, we have that
                        \begin{equation} \label{eqn:GammaToB}
                            M_{p,q} = \left(1 - \dfrac{q}{p} \right) \left( \dfrac{q}{p}\right)^\frac{q}{p-q} C_{p,q}^\frac{pq}{p-q}.
                        \end{equation}
                \end{prop}
    
                \begin{proof}
                    Let $f \in H^p$ with $f(0) = 1$. A direct computation shows that the function
                        \[
                            \lambda \longmapsto \lambda^\frac{q}{p-q} \left( \| f - 1\|_q^q - \lambda \| f \|_p^p\right), \quad \lambda > 0,
                        \]
                        attains its maximum at $\lambda = \dfrac{q \| f - 1\|_q^q}{p\|f\|_p^p}$.
                        Hence, \eqref{eqn:Gamma} yields that
                        \begin{eqnarray}
                            M_{p,q} & = & \sup_{f \in H^p, f(0) = 1} \left \{ \sup_{\lambda > 0} \{ \lambda^\frac{q}{p-q} (\| f - 1 \|_q^q - \lambda \| f \|_p^p) \}\right\} \nonumber \\
                                & = & \left(1 - \dfrac{q}{p} \right) \left( \dfrac{q}{p}\right)^\frac{q}{p-q} \left( \sup_{f \in H^p, f(0) = 1} \left \{ \dfrac{\| f - 1 \|_q}{\| f \|_p} \right\} \right)^{\frac{pq}{p-q}}. \label{eqn:MToB}
                        \end{eqnarray}
    
                    Since $q > \frac{4}{p^\ast}$, then $C_{p,q} > 1$ and therefore 
                        \begin{equation} \label{eqn:AlternativeExpression}
                            C_{p,q} = \sup_{f \in H^p, f(0) \neq 0} \left \{ \dfrac{\| \mathcal{B} f \|_q}{\| f \|_p} \right\} = \sup_{f \in H^p, f(0) = 1} \left\{ \dfrac{\|f - 1 \|_q}{\| f \|_p}\right\}.
                        \end{equation}
                        This concludes the proof.
                \end{proof}
    
                \begin{rem}
                    Suppose first that $p \geq 1$, so that
                    \[
                        \| f - 1 \|_q \leq \|f - 1 \|_p \leq \| f \|_p + 1.
                    \]
                        Observe from \eqref{eqn:Gamma} that
                        \[
                            \lambda^\frac{q}{p-q}\Gamma_{p,q} (\lambda) \leq \lambda^\frac{q}{p-q}\sup_{x \geq 1} \left\{ (x + 1)^q - \lambda x^p\right\} = \sup_{y \geq 0} \left \{ \left( y + \lambda^\frac{1}{p-q} \right)^q - y^p \right\}, \quad \lambda > 0.
                        \]
                        If $\lambda < 1$, there exists $y_0$ such that
                        \[
                            \lambda^\frac{q}{p-q}\Gamma_{p,q} (\lambda) \leq \max_{0 \leq y \leq y_0} \left \{ \left( y + \lambda^\frac{1}{p-q} \right)^q - y^p \right\}, \quad 0 < \lambda < 1.
                        \]
                        Then, the uniform continuity of $y \mapsto y^q$ on compact sets yields that
                        \begin{equation}
                            \label{eqn:aux1}
                            \limsup_{\lambda \to 0^+} \lambda^\frac{q}{p-q} \Gamma_{p,q} (\lambda) \leq \max_{0 \leq y \leq y_0} \left \{ y^q - y^p \right\} = \left(1 - \dfrac{q}{p} \right) \left( \dfrac{q}{p}\right)^\frac{q}{p-q} < M_{p,q}.
                        \end{equation}
    
                    When $p < 1$, we can use instead
                        \[
                            \| f - 1\|_q^q \leq \| f \|_q^q + 1 \leq \| f \|_p^q + 1
                        \]
                        to deduce \eqref{eqn:aux1}.
    
                    In any case, we will have that the set of maximizers
                        \[
                            \Lambda_{p,q} = \left \{ \lambda > 0 : \lambda^\frac{q}{p-q} \Gamma_{p,q}(\lambda) = M_{p,q} \right \}
                        \]
                        is a non-empty compact set. Every $\lambda \in \Lambda_{p,q}$ will have its own generator.
                \end{rem}
    
                \begin{proof}[Proof of Theorems~\ref{thm:Existence} and \ref{thm:Structurep} when $p > q > \frac{4}{p^\ast}$]
                    
                    Let $\lambda \in \Lambda_{p,q}$. For such value, let $f_\lambda = \Phi_\lambda \circ I$ for an inner function $I$ with $I(0) = 0$. Observe that $\Gamma_{p,q}(\lambda) > 0$ by definition of $\Lambda_{p,q}$, and therefore $U_\lambda(1) > V_\lambda(1)$. By Lemma~\ref{lem:GammaExtremals}, we will have that $\Gamma_{p,q} (\lambda) = \| f_\lambda - 1 \|_q^q - \lambda \| f_\lambda \|_p^p.$ as claimed. The identity \eqref{eqn:MToB} yields that
                            \[
                                \dfrac{\| \mathcal{B} f_\lambda\|_q}{ \| f_\lambda \|_p} \geq C_{p,q},
                            \]
                            so $f_\lambda$ must be extremal.

                        Conversely, if $f$ with $f(0) = 1$ is extremal for $\mathcal{B} : H^p \to H^q$, define
                            \[
                                \lambda_f = \dfrac{q \| f - 1 \|_q^q}{p\| f\|_p^p}.
                            \]
                            By \eqref{eqn:MToB},
                            \[
                                \lambda_f^\frac{q}{p-q} ( \| f - 1 \|_q^q - \lambda_f \| f\|_p^p) = M_{p,q}.
                            \]
                            Hence $\lambda_f \in \Lambda_{p,q}$ and
                            \[
                                \Gamma_{p,q} (\lambda_f) = \| f - 1 \|_q^q - \lambda_f \| f \|_p^p,
                            \]
                            so $f = \Phi_{\lambda_f} \circ I$ by Lemma~\ref{lem:GammaExtremals}.
                \end{proof}
    
                When $p = q$, the monotonicity of $\Gamma$ will allow us to establish the uniqueness of the generator.
        
                \begin{prop}
                    Let $0 < p < \infty$ and $p \neq 2$. Then $\Gamma_{p,p} (C_p^p) = 0$.
                \end{prop}
        
                \begin{proof}
                    Since $C_p > 1$, we may use \eqref{eqn:AlternativeExpression} (for $p = q$) to find $f \in H^p$ with $f(0) = 1$ such that
                        \[
                            \dfrac{\| f - 1 \|_p^p}{\| f \|_p^p} > \dfrac{C_p^p + 1}{2}.
                        \]
                        Hence, $\Gamma_p \left( \frac{C_p^p + 1}{2} \right) > 0$ by \eqref{eqn:Gamma}. Remark~\ref{rem:GammaBehavior} implies that $\Gamma_{p,p}$ has a (unique) root. Again, an application of \eqref{eqn:Gamma} yields that the root must be equal to $C_p^p$.
                \end{proof}
        
                \begin{proof}[Proof of Theorems~\ref{thm:Existence} and \ref{thm:Structurep} when $p = q$]
                    By Proposition~\ref{prop:Gamma}, there exists $f \in H^p$ with $f(0) = 1$ such that
                        \begin{equation} \label{eqn:ExtremalsP}
                            \| f - 1\|_p^p - C_p^p \| f \|_p^p = \Gamma_{p,p} (C_p^p) = 0,
                        \end{equation}
                        and thus $f$ is extremal.
                        
                        Conversely, it is plain that $\Gamma_{p,p}(C_p^p) > - C_p^p$, so Lemma~\ref{lem:GammaExtremals} and the fact that $\Gamma_{p,p}$ has a single root yield that $f$ is an extremal function if and only if it is of the form $f = \Phi_{C_p^p} \circ I$.
                \end{proof}

            \subsection{Further properties of the generators}

                \begin{proof}[Proof of Corollary~\ref{coro:Factorization}]
                    The requirement $p \geq q > \max \left \{ \frac{4}{p^\ast}, 2\right\}$ is equivalent to $(p,q) \in \mathcal{E}_+$. By Remark~\ref{rem:01Discrepancy}, we have that $0 \in \{ U_\lambda > V_\lambda \}$ for every admissible $\lambda$.

                    When $p > q$, for every $\lambda \in \Lambda_{p,q}$ we have that $0,1 \in \{ U_\lambda > V_\lambda \} \subset G$. Thus, its universal covering map satisfies the desired properties by Lemma~\ref{lem:ZeroesFactorizationPhi}.

                    If $p = q$ and $\lambda = C_p^p$, the same idea shows that $\Phi_\lambda$ does not have a singular inner factor and that its outer factor is invertible in $H^\infty$. We will conclude the proof by showing that $G$ is simply connected when $p \geq 3$.

                    To this end we will show first that, if $y \in \R$ is fixed, then
                        \[
                            (U_\lambda - V_\lambda) (a + \delta + yi) \leq (U_\lambda - V_\lambda) (a - \delta + yi)
                        \]
                        for $a \geq 0$ and $\delta > 0$. In other words, that
                        \begin{equation} \label{eqn:VerticalReflection}
                            u (z) \geq u \big( S(z) \big), \quad \Re z < a,
                        \end{equation}
                        where $u = U_\lambda - V_\lambda$ and $S$ is the reflection with respect to the line $\{ \Re{z} = a \}$. A direct computation shows that $\Delta V_\lambda (x+yi)$ is decreasing on $[0,\infty)$ (its derivative with respect to $x$ is negative) and $\Delta V_\lambda(x + yi) \leq \Delta V_\lambda(-x + yi)$ if $x \geq 0$. Then,
                        \[
                            \Delta V_\lambda (z) \geq \Delta V_\lambda \big( S(z) \big), \quad \Re z < a.
                        \]
                        The inequality \eqref{eqn:VerticalReflection} follows from Lemma~\ref{lem:Reflection}.

                    Next, we will check that $\{ U_\lambda = V_\lambda \}$ is path connected, so $\{ U_\lambda > V_\lambda \}$ is simply connected in particular. Let $z_1, z_2 \in \{ U_\lambda = V_\lambda \}$. Without loss of generality, assume that $0 \neq |z_1| \leq |z_2|$. Lemma~\ref{lem:AngularMonotonicity} implies that the arcs $\{ |z_j|e^{it} \, : \, |t| \leq | \Arg z_j | \}$, $j \in \{1, 2\}$ belong to $\{ U_\lambda = V_\lambda \}$. Similarly, \eqref{eqn:VerticalReflection} yields that $[|z_1|, |z_2|] \subset \{ U_\lambda = V_\lambda \}$ because $(U_\lambda - V_\lambda)(x)$ is non-increasing on $[0, \infty)$.

                    We conclude the proof by observing that $G = \{ U_\lambda > V_\lambda \}$. On the contrary, suppose that there exists $r \in G \cap \{ U_\lambda = V_\lambda \} = \mathcal{C}$. Since $U_\lambda(R+1) = V_\lambda(R+1)$, the above argument shows that $[r, R+1] \subset \{ U_\lambda = V_\lambda \}$. But $G$ is open, so $\mathcal{C}$ would be uncountable contradicting Lemma~\ref{lem:Countability}. Lemma~\ref{lem:ZeroesFactorizationPhi}.\eqref{lem:ZeroesPhi} concludes the proof.
                \end{proof}

	\bibliographystyle{amsplain}
	\bibliography{Biblio}
	
\end{document}